\ifdefined\XeTeXversion\else\pdfoutput=1\fi
\documentclass[11pt,a4paper]{amsart}
\usepackage[T1]{fontenc}
\ifdefined\XeTeXversion\else\usepackage[utf8]{inputenc}\fi
\usepackage{lmodern,microtype}
\usepackage[margin=27mm]{geometry}
\usepackage{amsmath,amssymb,mathtools}
\usepackage[dvipsnames]{xcolor}
\usepackage{tikz}
\usetikzlibrary{arrows.meta,positioning,backgrounds}
\definecolor{descentblue}{HTML}{155B77}
\definecolor{descentred}{HTML}{963C32}
\tikzset{
  diagram arrow/.style={-{Stealth[length=2mm]},semithick},
  diagram point/.style={circle,fill=black,inner sep=1.55pt},
  diagram box/.style={rounded corners=2pt,draw=descentblue,fill=descentblue!6,inner sep=6pt,align=center},
  diagram text/.style={font=\small,align=center}
}
\usepackage[colorlinks=true,linkcolor=blue,citecolor=ForestGreen,urlcolor=blue,linktoc=page]{hyperref}
\usepackage[capitalise,noabbrev]{cleveref}
\hypersetup{pdftitle={Gauge Descent for Wrapped Fukaya Categories of Cotangent Presentations},pdfauthor={Nima Moshayedi},pdfsubject={Floer theory, coisotropic reduction, and cotangent descent},pdfkeywords={relational symplectic groupoids, Fukaya categories, canonical relations, Cech descent}}
\newtheorem*{theoremA}{Theorem A}
\newtheorem*{theoremB}{Theorem B}
\newtheorem*{theoremC}{Theorem C}
\newtheorem{theorem}{Theorem}[section]
\newtheorem{proposition}[theorem]{Proposition}
\newtheorem{corollary}[theorem]{Corollary}
\newtheorem{lemma}[theorem]{Lemma}
\theoremstyle{definition}
\newtheorem{definition}[theorem]{Definition}
\newtheorem{example}[theorem]{Example}
\newtheorem{problem}[theorem]{Problem}
\theoremstyle{remark}
\newtheorem{remark}[theorem]{Remark}
\numberwithin{equation}{section}
\newcommand{\kk}{\Bbbk}
\newcommand{\cF}{\mathcal F}
\newcommand{\cO}{\mathcal O}
\newcommand{\cB}{\mathcal B}
\newcommand{\cR}{\mathcal R}
\newcommand{\ov}[1]{\overline{#1}}
\newcommand{\Gr}{\operatorname{Gr}}
\newcommand{\Tot}{\operatorname{Tot}}
\newcommand{\Sh}{\operatorname{Sh}_{c}}
\newcommand{\HF}{\operatorname{HF}}

\newcommand{\Hom}{\operatorname{Hom}}
\newcommand{\RHom}{\mathbf{R}\!\operatorname{Hom}}
\newcommand{\RG}{\mathbf{R}\Gamma}
\newcommand{\R}{\mathbf{R}}
\newcommand{\dd}{\mathrm d}
\newcommand{\pt}{\mathrm{pt}}
\newcommand{\bfk}{\underline{\kk}}
\title[Gauge Descent for Wrapped Fukaya Categories]{Gauge Descent for Wrapped Fukaya Categories of Cotangent Presentations}
\author{Nima Moshayedi}
\address{Institut f\"ur Mathematik, Universit\"at Z\"urich, Winterthurerstrasse 190, CH-8057 Z\"urich, Switzerland}
\email{nima.moshayedi@math.uzh.ch}
\date{5 December 2026}
\begin{document}
\begin{abstract}
We use microlocal sheaf theory to prove descent of perfect partially wrapped Fukaya categories along proper real analytic submersions, with horizontally lifted cotangent stops. Face maps give compact-preserving graph-kernel functors. The diagonal degeneracy fails to preserve compactness for every positive-dimensional closed connected fibre over a point. We identify the finite Amitsur stages with the sheaf cochains of fibrewise joins. The exponent bounds sectional-category weights and agrees, over a simply connected base and rational coefficients, with module sectional category up to normalization. The kernel at each stage is the corresponding power of the ideal of wrapped morphisms killed by pullback. Euler classes give sharp examples. The same algebra computes the ambient wrapped morphism bimodule. For smooth complete toric varieties we prove compactness for each term and the totalization of the resolved relational convolution, and compute a line-bundle product in a Heisenberg presentation.
\end{abstract}
\maketitle
\setcounter{tocdepth}{1}
\begingroup
\fontsize{10}{12}\selectfont
\tableofcontents
\endgroup
\section{Introduction}

Let $r:E\to Q$ be a proper surjective real analytic submersion. We reconstruct the perfect partially wrapped Fukaya category of $T^*Q$ using the face maps of the \v{C}ech nerve of $r$, and identify the morphisms killed at each finite stage.

Put $E_j=E^{\times_Q(j+1)}$ with projection $r_j:E_j\to Q$. Fix a conic microsupport bound $\Lambda\subset T^*Q$ containing the zero section and defining a closed subanalytic isotropic stop at infinity. At level $j$ use the horizontal lift $\Lambda_j=r_j^\sharp\Lambda$. Write $\mathcal D_\Lambda(Q)$ for the sheaves of $\kk$-complexes with this bound over a field $\kk$, and $(-)^{\mathrm c}$ for compact objects. The microlocal Morse equivalence identifies the compact sheaf categories with the opposite perfect wrapped categories \cite[Theorem~1.1]{GPSMorse}, where we use graph sheaf kernels to specify the transition functors.

\begin{theoremA}[\Cref{thm:wrapped-descent,prop:degeneracy}]
The inverse images of the face maps induce an equivalence
\[
 \mathcal D_\Lambda(Q)^{\mathrm c}
    \simeq \lim_{[j]\in\Delta_{\mathrm{inj}}}\mathcal D_{\Lambda_j}(E_j)^{\mathrm c},
\]
where $\Delta_{\mathrm{inj}}$ consists of order-preserving injections. A descended sheaf is compact if its degree-zero term is compact. For every closed connected positive-dimensional real analytic manifold $F$, in the presentation $F\to\pt$ with empty stop, the first degeneracy fails to preserve compact objects.
\end{theoremA}

A face projection forgets a representative. Its properness gives adjoints that preserve colimits in the relevant microlocal categories. The first degeneracy has a different geometric form: it repeats a representative by the diagonal $F\to F\times F$. On local systems its restriction takes a free based-loop-space module to one with an extra copy of the chains on $\Omega F$ as coefficients. These chains are never perfect over $\kk$ for such an $F$. The face maps nevertheless suffice to compute the full limit in the large sheaf categories. To pass from the large limit to the perfect categories we prove that compactness is detected by $r^*$.

The algebra of fibre cochains is $A_r=\R r_*\bfk_E$, with unit fibre $J_r=\operatorname{fib}(\bfk_Q\to A_r)$ and fibre map $\alpha:J_r\to\bfk_Q$. The tower we use is the Amitsur tower of Mathew--Naumann--Noel, and its depth is their $A_r$-exponent of the unit \cite[Definition~4.8 and Proposition~2.14]{MNN}. Our estimates make $A_r$ descendable in the sense of Mathew \cite[Definition~3.18]{Mathew}.

\begin{theoremB}[\Cref{prop:join-totalization,cor:msecat,cor:invisible-ideal,thm:schwarz}]
Let $\operatorname{exp}_{\kk}(r)$ be the least $N\ge1$ with $\alpha^{\otimes N}=0$. If $I$ is the ideal of compact wrapped morphisms killed by $r^*$ in the sheaf convention, then $I^N$ is exactly the kernel of comparison through \v{C}ech degree $N-1$. Through that degree the Amitsur totalization is the sheaf direct image of the constant sheaf on the $N$-fold fibrewise join. In particular the exponent satisfies
\[
 \operatorname{nil}\ker\!\bigl(H^*(Q;\kk)\xrightarrow{r^*}H^*(E;\kk)\bigr)
 \ \le\ \operatorname{exp}_{\kk}(r)\ \le\ \operatorname{secat}(r),
\]
Here $\operatorname{secat}(r)$ counts the open sets needed to cover $Q$ by section domains. Over $\mathbb Q$ one has $\operatorname{msecat}(r)+1\le\operatorname{exp}_{\mathbb Q}(r)$ in the reduced convention for module sectional category, with equality when $Q$ is simply connected. If the reduced cohomology of every fibre vanishes below degree $b$, then $\operatorname{exp}_{\kk}(r)\le\lfloor \dim Q/(b+1)\rfloor+1$. For $\ell\ge1$, the Hopf bundle over $\mathbb{CP}^\ell$ attains these bounds with exponent $\ell+1$.
\end{theoremB}

\begin{figure}[tbp]
\centering
\begin{tikzpicture}[x=1cm,y=1cm,diagram text]
  \draw[rounded corners=5pt,fill=descentblue!5,draw=descentblue!70] (0,0) rectangle (7.6,2.32);
  \node[anchor=west] at (0.15,2.03) {$C\subset X$};
  \foreach \x in {1.55,2.55,5.45,6.45} {
    \draw[descentblue!40,densely dashed] (\x,0.16)--(\x,2.15);
  }
  \draw[descentblue,very thick] (4,0.16)--(4,2.15);
  \node[anchor=west,text=descentblue] at (4.12,2.05) {$F_h=q^{-1}(h)$};
  \foreach \y/\name in {1.73/c_0,1.1/c_1,0.45/c_2} {
    \node[diagram point] at (4,\y) {};
    \node[anchor=east] at (3.88,\y) {$\name$};
  }
  \draw[descentred,diagram arrow] (4.40,1.70) to[bend left=41] node[right] {$L_2$} (4.40,1.13);
  \draw[descentred,diagram arrow] (4.40,1.06) to[bend left=41] node[right] {$L_2$} (4.40,0.49);
  \draw[diagram arrow,descentblue] (4,-0.12) -- node[right] {$q$} (4,-1.02);
  \draw[semithick] (0.45,-1.22) -- (7.2,-1.22);
  \node[diagram point] at (4,-1.22) {};
  \node[below] at (4,-1.24) {$h$};
  \node[anchor=west] at (0.15,-1.52) {$H$};
\end{tikzpicture}
\caption{A characteristic fibre and two uses of the gauge relation. Once $c_0$ and $c_2$ are fixed over $h$, the middle representative $c_1$ can be any point of $F_h$. The horizontal and vertical directions are schematic.}
\label{fig:fibres}
\end{figure}
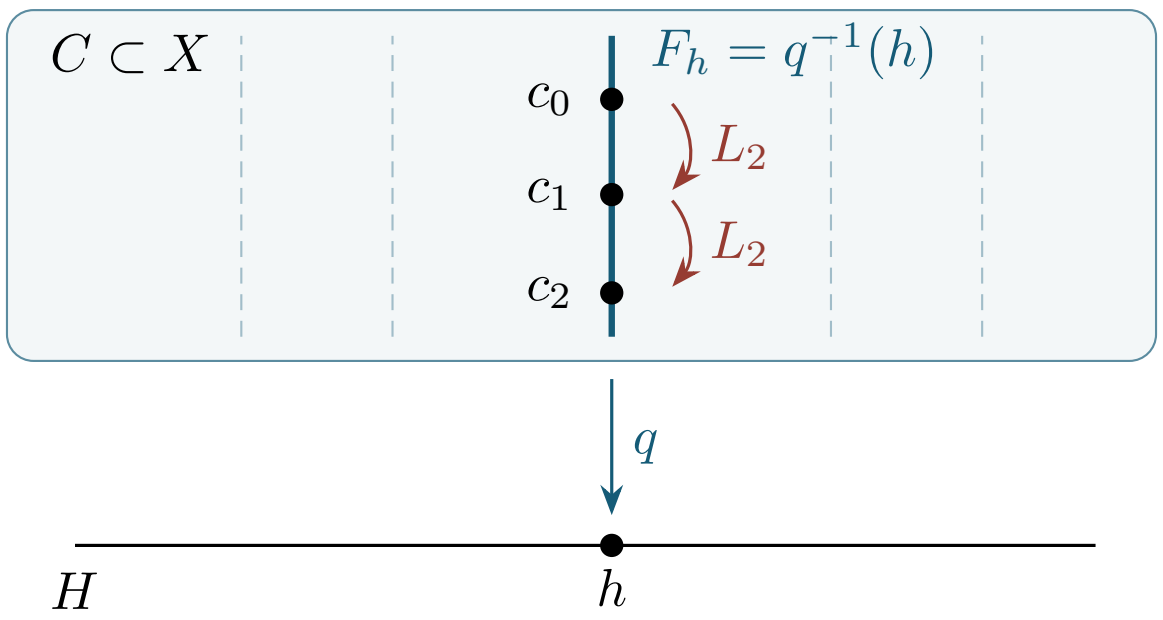

These theorems apply to cotangent presentations of relational symplectic groupoids. A smooth coisotropic presentation $q:C\to H$ identifies representatives of a reduced arrow by the characteristic relation $L_2=C\times_H C$ \cite{CC}. Its set-theoretic square is again $L_2$, and the space of middle representatives in the composite is an entire fibre of $q$ (\cref{fig:fibres}). An ordinary derived kernel retains the cohomology of that fibre. For $C=E\times_Q T^*Q$ and $H=T^*Q$, the nerve in Theorem A resolves the choices of representative. Theorem B measures how many stages of this resolution are needed on morphisms. In particular the twisted Euler class in \cref{ex:twisted} is detected by the sheaf exponent even though the global rational cochain unit splits.

The comparison at degree zero is pullback by $r$. The following result computes the morphism bimodule between its images and the composition on that bimodule.

\begin{theoremC}[\Cref{thm:ambient-morphisms}]
The ambient mapping complex between the images of $G$ and $F_0$ under $r^*$ is $\RHom(G,F_0\otimes A_r)$ in the sheaf convention. Composition is given by the multiplication of $A_r$. For $r:S(V)\to Q$ with $V$ oriented, the maps between the reduced and ambient morphism bimodules lie in the Gysin triangle with connecting map induced by $e(V)$.
\end{theoremC}

\subsection{Convolution and the toric application}

A relational presentation also has a ternary multiplication relation $L_3$. For cotangent groupoids we compute the convolution by resolving the choices of input representatives in $L_3$ at each output level. For the toric stop, \cref{thm:wrapped-toric-product} proves that the individual terms and their totalization belong to the perfect wrapped category. The Heisenberg example computes the product of two line-bundle objects directly from this resolution. The transverse description for an already chosen reduced Floer theory is recalled in \cref{rem:transverse}.

\subsection{Relation to previous work}

Cattaneo--Contreras give relational symplectic groupoids and their relationship with smooth symplectic groupoid reduction \cite[Theorem~3.8 and Proposition~4.1]{CC}. Pascaleff describes monoidal structures for symplectic groupoids under the appropriate Floer hypotheses and identifies structural cotangent kernels \cite{Pascaleff}. Wehrheim--Woodward, Ma'u--Wehrheim--Woodward, and Lekili--Lipyanskiy establish functoriality and composition results for suitable quilted correspondences \cite{WW,MWW,LL}. The clean compositions here have positive-dimensional fibres, as computed in \cref{prop:clean}. Immersed correspondence functors and figure-eight compactifications address additional phenomena in geometric composition \cite{FukayaImmersed,BW}. Symplectic vortex methods compare invariants across Hamiltonian reduction \cite{GaioSalamon,Woodward}. The equations in those comparisons include gauge fields. The transverse construction here uses local sections of a submersion and the chosen theory on its reduction.

The cotangent results use the microlocalization of Nadler--Zaslow and Nadler for bounded branes \cite{NZ,Nadler}, and the microlocal Morse theorem and the sheaf formalism for wrapped kernels for compact wrapped objects \cite{GPSMorse,GKLW}. Nadler gives a local-to-global model using coisotropic Morse cells \cite{NadlerMorse}. Sectorial descent of wrapped Fukaya categories uses colimits over sectorial covers \cite{GPS}. Our limit uses pullbacks over the nerve of a proper submersion. The compactness detection and degeneracy obstruction justify computing this limit in perfect wrapped categories. The finite-stage calculation relates the homotopy-theoretic exponent to the module sectional category of Fern\'andez Su\'arez--Ghienne--Kahl--Vandembroucq \cite{FGKV} and interprets it in terms of wrapped morphisms. Carrying out the comparison in sheaves allows arbitrary field coefficients and retains the monodromy of the fibre cochains. Floer--Gysin sequences for spherically fibred correspondences and circle bundles are constructed directly in symplectic Floer settings by Perutz and Biran--Khanevsky \cite{Perutz,BK}. Gao constructs wrapped correspondence functors in an enlarged theory involving immersed Lagrangians \cite{Gao}. Theorem C concerns the morphism bimodule on all perfect stopped cotangent objects under the graph functor. It derives the comparison from sheaf kernels and supplies the first stage of the higher Euler-power obstruction in Theorem B.

\subsection{Conventions}

Write $\ov X=(X,-\omega_X)$. A correspondence $X\dashrightarrow Y$ is a Lagrangian in $\ov X\times Y$. Compositions of relations are set-theoretic unless a fibre product or a functor is indicated. We use cohomological grading, so $H^i(V[a])=H^{i+a}(V)$. In the transverse Floer model the analytic and orientation data are those of the chosen uncurved reduced theory, for example the compact exact model of \cite{Seidel}. The sheaf equivalences are enhanced, and the bounded Nadler--Zaslow brane model and the toric application use complex coefficients. The wrapped results use the compact objects of the unbounded category. These can have infinite-dimensional stalks. Singular reductions and the data they would require are discussed in \cref{sec:open}.

\section{Cotangent presentations and their relations}\label{sec:geometry}

\begin{definition}\label{def:presentation}
A \emph{smooth coisotropic presentation} consists of a finite-dimensional relational symplectic groupoid $(X,L,I)$ in the sense of \cite{CC} with the following properties. The support $C$ of the characteristic equivalence relation is embedded coisotropic. Its quotient map $q:C\to H$ is a surjective submersion onto a Hausdorff symplectic manifold, with $q^*\omega_H=\omega_X|_C$ and connected fibres. The pullback identity and submersivity give $\ker\dd q=(TC)^{\omega_X}$. The reduced groupoid $H\rightrightarrows M$ is smooth. The structural relations on $X$ are the embedded saturated pullbacks
\begin{equation}\label{eq:relations}
 L_1=q^{-1}(e(M)),\qquad
 L_2=C\times_H C,\qquad
 L_3=(q\times q\times q)^{-1}\Gr(m),
\end{equation}
where $e$ is the unit and $m:H^{(2)}\to H$ is the multiplication. The inversion involution preserves $C$ and descends to inversion on $H$.
\end{definition}

Here $H^{(2)}$ consists of pairs $(h_1,h_2)$ with $s(h_1)=t(h_2)$. The cyclic form of the multiplication relation uses three representatives $c_1,c_2,c_3$ for which the corresponding reduced arrows are cyclically composable and their ordered product is a unit. Applying $I$ to the third entry gives the convention for $L_3$ in \eqref{eq:relations}. The relational identities give saturation as sets: composing on a leg with $L_2$ allows every representative of its reduced value. We require the indicated lifts of the reduced relations as embedded boundary conditions. For the cotangent examples we verify it by construction.

\begin{lemma}\label{lem:pullback}
Let $S\subset H$ be an embedded Lagrangian. Its saturated lift $q^{-1}(S)$ is Lagrangian in $X$. The statement also holds for products of coisotropic reductions with reversed symplectic forms on any factors.
\end{lemma}
\begin{proof}
Write $\dim H=2n$ and $\operatorname{rank}\ker\dd q=f$. Then $\dim C=2n+f$ and $\dim X=2n+2f$. Submersion gives $\dim q^{-1}(S)=n+f$, and the pullback identity for the symplectic forms proves isotropy. The product statement follows by applying the same argument to the signed product forms.
\end{proof}

Conversely, a saturated Lagrangian $K\subset C$ with embedded image and submersive restriction $q|_K$ descends to a Lagrangian. Indeed $TK$ contains the vertical tangent bundle, so the image of $TK$ has dimension $n$ and is isotropic. For two lifted Lagrangians, each transverse intersection downstairs lifts to a whole fibre upstairs.

An identity that will be used repeatedly is
\[
 q^{-1}(S_0)\cap q^{-1}(S_1)=q^{-1}(S_0\cap S_1).
\]
If $S_0$ and $S_1$ meet transversely at $h$, the intersection along $F_h$ is clean, with tangent intersection $\ker\dd q$. A fibre is therefore a family of representatives of a transverse intersection, even if the two lifted branes are themselves compact.

\subsection{Factorization of the relations}

Define $P:X\dashrightarrow H$ by $P=\{(c,q(c)):c\in C\}$. The graph is Lagrangian because the form vanishes on it and its dimension is $2n+f$. The structure relations factor as
\begin{align}
 L_2 &= P^{\mathsf t}\circ P, &
 P\circ P^{\mathsf t}&=\Delta_H,\\
 L_3 &= P^{\mathsf t}\circ\Gr(m)\circ(P\times P), &
 L_1 &=P^{\mathsf t}\circ e(M).\label{eq:factor}
\end{align}
These identities follow by solving the relation constraints at fixed exterior endpoints. In particular, for any $(h,h)\in\Delta_H$, the composition fibre of $P\circ P^{\mathsf t}$ is $q^{-1}(h)$.

\begin{proposition}\label{prop:clean}
The fibre product for $L_2\circ L_2$ is clean and projects onto $L_2$ by a submersion with fibre $q^{-1}(h)$ over a pair with common image $h$. For a planar binary tree $T$ with $k\geq2$ inputs, form the iterated fibre product of the copies of $L_3$ at its vertices. It is clean. Its projection to the exterior relation is a submersion with fibre the product of the characteristic fibres over all $k-2$ internal edges.
\end{proposition}
\begin{proof}
For $L_2\circ L_2$ the full fibre product is $C\times_H C\times_H C$. Forgetting the middle variable is a base change of $q$, so its differential has kernel $\ker\dd q$ in that variable. To check cleanliness in $X$, the linearized equality at an intermediate endpoint identifies the two tangent vectors in $T_cX$. Both already lie in $T_cC$. After this identification the remaining linear equations say that all three images under $\dd q$ agree, which are exactly the tangent equations of the displayed fibre product.

For the tree, let $D_k\subset C^{k+1}$ be the exterior relation, the inverse image under $q^{k+1}$ of the graph of the $k$-fold product on the manifold $H^{(k)}$ of composable $k$-tuples. This graph is embedded since it is a graph over $H^{(k)}$. Each internal edge $e$ has a reduced arrow $h_e$ determined by the ordered partial product of its leaves. Thus the full iterated fibre product is
\begin{equation}\label{eq:tree}
  D_k\times_{H^{k-2}} C^{k-2},
  \qquad
  D_k\longrightarrow H^{k-2},\quad c\longmapsto (h_e(c))_e.
\end{equation}
Indeed the vertex equations force these reduced values inductively from the leaves to the root. Once these values are fixed, each choice in the indicated fibre satisfies all vertex equations. To verify cleanliness, identify the ambient tangent variables on the two ends of each internal edge and eliminate their projected values in the same order. The linearized vertex equations now require a tangent vector to $D_k$ together with $\dd q(\dot c_e)=\dd h_e(\dot c)$ for every internal edge. These are exactly the tangent conditions in \eqref{eq:tree}. Submersivity of $q^{k-2}$ gives the exact sequence
\[
  0\longrightarrow \bigoplus_e\ker\dd q_{c_e}
  \longrightarrow T_{(c,(c_e))}(D_k\times_{H^{k-2}}C^{k-2})
  \longrightarrow T_cD_k\longrightarrow0
\]
and the asserted description of the fibres.
\end{proof}

For $k=3$, the two parenthesizations have the same exterior relation, with one intermediate fibre each. Its positive dimension prevents the projection in \cref{prop:clean} from being an embedding when $f>0$. As a consequence, the embedded-composition theorem of \cite{MWW} does not apply directly to these lifted relations.

\subsection{Underlying relational symplectic groupoid}

Let $r:E\to Q$ be a proper surjective real analytic submersion. For the interpretation as a presentation by characteristic leaves, assume the fibres are connected. The nerve and sheaf comparisons also allow disconnected fibres. For each $e\in E$, every element of $C_e=(\ker \dd r_e)^\circ$ has the unique form $\dd r_e^*\xi$ for $\xi\in T^*_{r(e)}Q$. Set $q(e,\dd r_e^*\xi)=(r(e),\xi)$. Denote by $\theta_E$ and $\theta_Q$ the tautological one-forms. They satisfy $\theta_E|_C=q^*\theta_Q$, by evaluation on tangent vectors. Since $q$ is submersive and $C$ has the corresponding codimension, $C$ is coisotropic and its characteristic leaves are the fibres of $q$. Fibrewise addition gives the reduced groupoid $T^*Q\rightrightarrows Q$ and fibrewise negation lifts inversion to $T^*E$. The lifted unit is the zero section of $T^*E$.

To verify the relational structure, lift the cyclic relation of the reduced groupoid by $q^3$. It is Lagrangian by \cref{lem:pullback} with the signs of the cyclic relation. In each fibre of $T^*Q$, its equation is $\xi_0+\xi_1+\xi_2=0$. The derived multiplication relation in $\ov X^2\times X$ is $\xi_0+\xi_1=\xi_2$. All the relation equations on external legs are the pullbacks of the reduced equations. Compositions involving an internal leg of $C$ admit the needed lifts by surjectivity, so associativity, the unit equations modulo $L_2$, and saturation follow. Composing the multiplication relation with the lifted unit in one input gives $L_2$. The induced source and target both send $(e,\dd r_e^*\xi)$ to $r(e)$, hence are smooth submersions. The unit quotient is $Q$, and $C$ is the support of $L_2$. This realizes the smooth presentation of \cref{def:presentation}.

For each $j\geq0$ set $r_j:E_j\to Q$ and $i_j:E_j\hookrightarrow E^{j+1}$. The conormal bundle is
\begin{equation}\label{eq:conormal}
 N^*E_j=
 \left\{\bigl(e_i,\dd r_{e_i}^*\eta_i\bigr)_{i=0}^j:
     (e_i)\in E_j,\quad
     \sum_{i=0}^{j}\eta_i=0\right\}\subset T^*(E^{j+1}).
\end{equation}
Indeed, a tangent tuple to $E_j$ consists of vectors with common image under $\dd r$. A conormal covector annihilates vectors vertical in each factor, so it has the displayed form. It then pairs with any tangent tuple as the sum of the $\eta_i$ evaluated on the common image. Under the sign change on the input factors, \eqref{eq:conormal} for $j=1$ gives $L_2$ and for $j=2$ gives $L_3$. The characteristic equivalence relation and multiplication are therefore represented by the conormal branes of the constant sheaves $i_{1*}\bfk_{E_1}$ and $i_{2*}\bfk_{E_2}$ with the appropriate conventions for input signs.

The spaces $E_j$ can be read off from the presentation. The unit $L_1$ is $E$, and $E_j$ consists of $(j+1)$ zero covectors that are pairwise $L_2$-related. The conormals in \eqref{eq:conormal} live in $T^*(E^{j+1})$. The $j$-th category used in descent has ambient symplectic manifold $T^*E_j$ and retains the branes and their higher compatibilities over the whole space of related tuples.

\section{Face-map descent for perfect wrapped categories}\label{sec:wrapped-descent}

We first prove descent on compact objects of the unbounded microlocal categories and interpret the comparison via the microlocal Morse theorem. The face operators suffice for the limit and preserve compactness. The first degeneracy can fail to preserve it.

\subsection{Horizontal stops and the face operators}

Let $r:E\to Q$ be a proper surjective real analytic submersion of finite-dimensional real analytic manifolds, which may be noncompact. Write $d_Q=\dim Q$. In this section the fibres may be disconnected. Set $E_j=E^{\times_Q(j+1)}$ and $r_j:E_j\to Q$. Fix a closed conic subset $\Lambda\subset T^*Q$ containing the zero section, with closed subanalytic isotropic image $\Lambda^\infty$ in $S^*Q$. Put
\begin{equation}\label{eq:horizontal-stop}
 \Lambda_j=r_j^\sharp\Lambda
 :=\{(x,(\dd r_j)_x^*\xi):(r_j(x),\xi)\in\Lambda\}.
\end{equation}
These sets are closed, and their images at infinity are subanalytic and isotropic. Indeed, in submersion charts the construction takes the product with the zero section in the fibre coordinates, on which the tautological form vanishes. Write $\mathcal D(Q)$ for the unbounded derived category of $\kk$-sheaves on $Q$ and $\mathcal D_\Lambda(Q)$ for the full stable presentable subcategory of objects with microsupport in $\Lambda$, and write $(-)^{\mathrm c}$ for compact objects with respect to filtered colimits. This convention allows objects with infinite-dimensional stalks.

For unbounded complexes we use the microsupport tests by local cohomology, with the stable-coefficient noncharacteristic deformation lemma \cite[Theorem~4.1, p.~388]{RobaloSchapira}. Zhang explains the extension of the smooth inverse-image and proper direct-image estimates of \cite[Propositions~5.4.5 and~5.4.4]{KS} by the open-cone lens tests \cite[Remark~4.2]{Zhang}. For a submersion, in each product chart the exterior-product estimate gives $\operatorname{SS}(f^*G)\subset f^\sharp\operatorname{SS}(G)$, since the constant sheaf in the fibre directions has zero-section microsupport. For the reverse inclusion, pull back the test functions from the base. The supported local cohomology in a product chart is the pullback of the supported local cohomology downstairs for those test functions, so a nonzero test stalk downstairs gives a nonzero test stalk upstairs. This gives equality.

For proper direct image, a local cohomology test with closed support $Z'$ on the target satisfies
\[
 \R\Gamma_{Z'}\R f_*F\simeq\R f_*\R\Gamma_{f^{-1}(Z')}F,
\]
as follows from the fibre sequence for restriction to the open complement. Proper base change checks the stalk on the fibre. Properness allows the cotangent test neighborhood to be chosen uniformly over that fibre, since the inverse image of the closed microsupport under the cotangent pullback projects closedly to the target cotangent bundle. This gives the required direct-image bound. The inclusions $\mathcal D_\Lambda\subset\mathcal D$ preserve limits and colimits \cite[Proposition~3.1]{Zhang}. We use the enhanced proper base-change and projection-formula maps of \cite{Volpe}.

\begin{lemma}\label{lem:wrapped-adjoints}
Let $f:Y\to Z$ be a proper real analytic submersion of relative dimension $d_f$. Fix a closed conic support $\Xi$ on $Z$ and its cotangent pullback $f^\sharp\Xi$ on $Y$. The functors
\[
 f^*:\mathcal D_\Xi(Z)\longrightarrow\mathcal D_{f^\sharp\Xi}(Y),
 \qquad
 \R f_*:\mathcal D_{f^\sharp\Xi}(Y)\longrightarrow\mathcal D_\Xi(Z)
\]
preserve compact objects.
\end{lemma}
\begin{proof}
The smooth inverse-image formula gives the assertion about the target of $f^*$. For $\R f_*$ the proper microsupport bound tests $(z,\eta)$ by pulling $\eta$ back to some $y$ over $z$. If this pullback lies in $f^\sharp\Xi$, injectivity of $(\dd f_y)^*$ implies $(z,\eta)\in\Xi$. The proper direct image therefore takes values in the stated full subcategory. The ambient adjunction $f^*\dashv\R f_*$ restricts by fullness. As $\R f_*=\R f_!$ for a proper map, it preserves colimits, including in these subcategories. Hence $f^*$ preserves compact objects.

For the other adjunction, relative Verdier duality gives
$f^!G\simeq f^*G\otimes\operatorname{or}_f[d_f]$ for a submersion, where $\operatorname{or}_f$ is the relative orientation local system \cite[Section~3.3]{KS}. This formula is local on product charts, where the relative shift and orientation are the compactly supported cohomology of a fibre ball. Tensoring with a local system of finite perfect complexes preserves a microsupport bound, as can be checked where the local system is constant. Thus $\R f_!\dashv f^!$ also restricts to the displayed categories. The restricted $f^!$ preserves colimits, so $\R f_!$ preserves compact objects.
\end{proof}

Every map that omits coordinates from a tuple is a proper submersion whose source microsupport is the cotangent pullback of the target microsupport. It thus induces an exact functor on the compact parts. For a face projection $f:Y\to Z$, let $\Gamma_f=\{(f(y),y):y\in Y\}\subset Z\times Y$. The kernel is the constant sheaf on $\Gamma_f$ extended by zero. Reversing the sign of the input covector in its conormal gives the cotangent relation in $\ov{T^*Z}\times T^*Y$. Convolution with the kernel is $f^*$ by the projection formula, since the graph projects isomorphically to the output. For compact bases this is also convolution with the projection of that kernel to the product stop in the wrapped kernel formalism \cite[Lemma~5.4]{GKLW}. The projection on the output is redundant since $f^*$ already has the required microsupport. Thus the graph-kernel description specifies the transition functors as enhanced sheaf functors and hence as functors between the perfect wrapped categories under \cite{GPSMorse}. Gao's geometric functors use quilted wrapped theory in the unstopped setting \cite[Theorem~1.2]{Gao}. Comparing counts for the proper face graphs with the stopped kernels used here would require a further functorial comparison.

\subsection{Finite detection of compactness}

Let $A_r=\R r_*\bfk_E$, let $J_r=\operatorname{fib}(\bfk_Q\to A_r)$ in $\mathcal D(Q)$, and write $\alpha:J_r\to\bfk_Q$ for the fibre map. Both $A_r$ and $J_r$ are locally constant perfect complexes. Ehresmann local triviality and proper base change identify $A_r$ locally with the constant complex of cochains on a compact smooth fibre. The unit is injective in degree zero on each nonempty fibre. If for some $b\geq0$ every fibre has $\widetilde H^q(r^{-1}(x);\kk)=0$ for $q<b$, then
\begin{equation}\label{eq:wrapped-fibre-connectivity}
 \mathcal H^i(J_r)=0\qquad(i<b+1).
\end{equation}
In particular one can use $b=0$ for arbitrary nonempty fibres and $b=1$ for connected fibres.

\begin{lemma}\label{lem:nilpotent-gauge-fibre}
If $N(b+1)>d_Q$, the map $\alpha^{\otimes N}:J_r^{\otimes N}\to\bfk_Q$ is nullhomotopic. If $r^*F$ is compact in $\mathcal D_{\Lambda_0}(E)$, then $F$ is compact in $\mathcal D_\Lambda(Q)$.
\end{lemma}
\begin{proof}
The dual of the locally perfect complex $J_r^{\otimes N}$ has cohomology sheaves in degrees at most $-N(b+1)$. The hypercohomology spectral sequence, with $H^p(Q;-)=0$ for $p>d_Q$, gives
\[
 H^0\RG\bigl(Q;(J_r^{\otimes N})^\vee\bigr)=0
 \qquad\text{if }N(b+1)>d_Q .
\]
This is the group of maps $J_r^{\otimes N}\to\bfk_Q$ in the derived category, which proves the first assertion.

By the projection formula and \cref{lem:wrapped-adjoints}, $F\otimes A_r\simeq\R r_*r^*F$ is compact. Tensoring by a locally constant perfect complex and by its dual gives a colimit-preserving adjoint pair on $\mathcal D_\Lambda(Q)$, so this operation preserves compact objects. The tower of maps
\[
 F\otimes J_r^{\otimes (k+1)}
 \xrightarrow{\mathrm{id}\otimes\alpha}
 F\otimes J_r^{\otimes k}
 \qquad (0\le k<N)
\]
has successive cofibres $F\otimes J_r^{\otimes k}\otimes A_r$, which are compact. By taking iterated cofibres, the cofiber of $F\otimes J_r^{\otimes N}\to F$ is compact. This map is nullhomotopic by the first assertion, so $F$ is a retract of the cofiber and is compact.
\end{proof}

\subsection{The wrapped descent theorem}

Let $\Delta_{\mathrm{inj}}$ be the category of nonempty finite ordinals and order-preserving injections. Its maps act on the microlocal categories by pullbacks of face maps.

\begin{theorem}\label{thm:wrapped-descent}
Restriction to the face operators gives a canonical equivalence of small idempotent-complete stable categories
\begin{equation}\label{eq:wrapped-descent}
 \mathcal D_\Lambda(Q)^{\mathrm c}
 \xrightarrow{\sim}
 \lim_{[j]\in\Delta_{\mathrm{inj}}}\mathcal D_{\Lambda_j}(E_j)^{\mathrm c}.
\end{equation}
Under the Ganatra--Pardon--Shende equivalence, \eqref{eq:wrapped-descent} identifies the perfect wrapped category of the stopped $T^*Q$ (with the opposite convention) with the limit of the corresponding categories of $E_j$. The transition functors are the face graph functors. Compactness of a descended object is detected in degree zero.
\end{theorem}
\begin{proof}
The inclusion $\Delta_{\mathrm{inj}}\hookrightarrow\Delta$ is initial \cite[Lemma~6.5.3.7]{LurieHTT}. For each $[n]$, its comma category over $[n]$ consists of all order-preserving maps $[j]\to[n]$, with injective maps of domains as morphisms over $[n]$. Appending a last vertex with value $n$ defines an endofunctor. The inclusion of the original ordinal gives a natural transformation from the identity to this endofunctor. The inclusion of the last vertex gives a natural transformation from the constant functor at the vertex $n$ to the same endofunctor. The comma category has contractible nerve, so initiality gives the same limit of any cosimplicial diagram.

For the large sheaf categories without microsupport bounds, descent along $r$ holds by the local-section criterion \cite[Proposition~A.2]{Harr}. Over a section domain $U$, insert the section as the first entry of each tuple. This gives an extra degeneracy of the augmented nerve. Inverse image gives a split augmented cosimplicial diagram of sheaf categories, whose augmentation is an absolute limit \cite[Lemma~6.1.3.16]{LurieHTT}. Open-cover descent globalizes this comparison by commuting the two limits. We may therefore compute the sheaf limit using only faces. The restricted diagram is a levelwise full subdiagram, since the face maps preserve the support condition. The restriction of the comparison is an equivalence. The submersion formula gives one direction, and in the other direction $\operatorname{SS}(r^*F)\subset\Lambda_0$ implies $\operatorname{SS}(F)\subset\Lambda$ by surjectivity and the same exact formula. This uses only the support of the degree-zero component.

The compact categories on the right of \eqref{eq:wrapped-descent} form a diagram by \cref{lem:wrapped-adjoints}. The limit is full in the large limit and consists of the cones with compact component at every vertex. Any such cone comes from an $F$ with compact $r^*F$, which implies that $F$ is compact by \cref{lem:nilpotent-gauge-fibre}. Conversely every $r_j^*$ preserves compacts by \cref{lem:wrapped-adjoints}. This proves \eqref{eq:wrapped-descent}. The stops satisfy the assumptions of \cite[Theorem~1.1]{GPSMorse}, which identifies the compact sheaf categories with the indicated opposite Fukaya categories. The graph kernels specify the functors under this equivalence.
\end{proof}

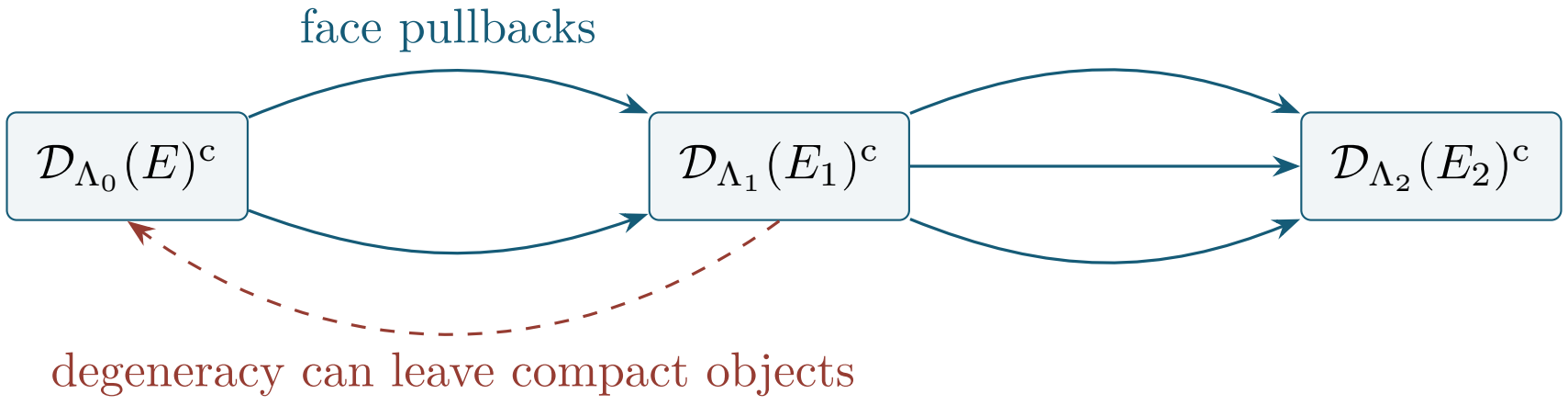
\begin{figure}[tbp]
\centering
\begin{tikzpicture}[diagram text,x=1cm,y=1cm]
 \node[diagram box] (a) at (0,0) {$\mathcal D_{\Lambda_0}(E)^\mathrm{c}$};
 \node[diagram box] (b) at (4.7,0) {$\mathcal D_{\Lambda_1}(E_1)^\mathrm{c}$};
 \node[diagram box] (c) at (9.4,0) {$\mathcal D_{\Lambda_2}(E_2)^\mathrm{c}$};
 \draw[diagram arrow,descentblue] (a) to[bend left=22] node[above] {face pullbacks} (b);
 \draw[diagram arrow,descentblue] (a) to[bend right=20] (b);
 \draw[diagram arrow,descentblue] (b) to[bend left=22] (c);
 \draw[diagram arrow,descentblue] (b) -- (c);
 \draw[diagram arrow,descentblue] (b) to[bend right=22] (c);
 \draw[diagram arrow,descentred,dashed] (b.south) to[bend left=36]
    node[below] {degeneracy can leave compact objects} (a.south);
\end{tikzpicture}
\caption{The diagram on compact objects uses pullbacks of projections that omit representatives. The dashed return arrow represents restriction along a repeated coordinate in the large category. It need not induce a functor on compact objects.}
\label{fig:wrapped-faces}
\end{figure}

\begin{proposition}\label{prop:degeneracy}
Let $F$ be a positive-dimensional closed connected real analytic manifold, and take the presentation $F\to\pt$ with the empty stop. Then the diagonal pullback
\[
       \Delta_F^*:\operatorname{Loc}(F\times F;\kk)\longrightarrow
                       \operatorname{Loc}(F;\kk)
\]
does not preserve compact objects. Thus the full nerve with its ordinary inverse-image functors does not restrict to a diagram of perfect wrapped categories.
\end{proposition}
\begin{proof}
Here $\operatorname{Loc}$ denotes all derived local systems. Identify them with modules over the chains on the based loop space, using monodromy on the fundamental infinity-groupoid. Let $G$ be a group model for $\Omega F$ and put $B=C_*(G;\kk)$ with its Pontryagin product. On $F\times F$ the regular module $C_*(G\times G;\kk)$ is compact. Diagonal pullback restricts its action to the diagonal copy of $G$. As a left $G$-space, $G\times G$ with this action is isomorphic to the product of the regular action on the first copy and the trivial action on the second, by $(g,h)\mapsto(g,g^{-1}h)$. The K\"unneth map on chains identifies the restricted module with $B\otimes_\kk C_*(G;\kk)$ as a left $B$-module. Extension of scalars along $B\to\kk$ preserves compacts, since its right adjoint, restriction of scalars, preserves filtered colimits. Thus compactness of the restricted module would imply that $C_*(\Omega F;\kk)$ is perfect over $\kk$.

If $\pi_1(F)$ is infinite, degree-zero loop homology is already infinite-dimensional. Otherwise the universal cover $\widetilde F$ is a simply connected closed manifold of positive dimension $d$. Its top homology over $\kk$ is nonzero by orientability. If $H_*(\Omega\widetilde F;\kk)$ were bounded above, let $s$ be its highest nonzero degree. In the homological Serre spectral sequence of the based path fibration over $\widetilde F$, the term at $(d,s)$ is nonzero. An incoming differential would require base degree greater than $d$, and an outgoing differential would require fibre degree greater than $s$. It therefore survives, contradicting contractibility of the based path space. Since $\Omega\widetilde F$ is equivalent to the identity component of $\Omega F$, this also rules out perfection of $C_*(\Omega F;\kk)$.
\end{proof}

For $F=S^1$ the failure is already visible in an ordinary algebra. Diagonal restriction takes the regular $\kk[x^{\pm1},y^{\pm1}]$-module to the same algebra over $\kk[t^{\pm1}]$ through $t\mapsto xy$. It is free of infinite rank over the latter ring. Thus the distinction in \cref{fig:wrapped-faces} occurs even for the simplest positive-dimensional gauge fibre. Objects in the restricted limit retain their degeneracy compatibility in the large sheaf model by initiality.

Properness also matters for the face construction. For the analytic submersion $\mathbb Z\to\pt$ from a countably infinite discrete manifold, the pullback of $\kk$ is the family $(\kk)_{n\in\mathbb Z}$ in $\prod_{n\in\mathbb Z} D(\kk)$. It is the filtered colimit of its finite-support subfamilies. Its identity cannot factor through any finite-support subfamily, so it is not compact. This example concerns the augmentation even though the submersion has local sections.

\subsection{Cohomological descent on the nerve}\label{sec:cohomological-descent}

For any $F\in\mathcal D(Q)$ the augmentation is an equivalence
\begin{equation}\label{eq:cohomological-descent}
 F \xrightarrow{\sim}\Tot_{[j]\in\Delta}\R(r_j)_*r_j^*F .
\end{equation}
The totalization is in $\mathcal D(Q)$. For every test object $G$ of this category, mapping out of $G$ commutes with the limit. By adjunction the mapping complexes on the right are $\RHom_{E_j}(r_j^*G,r_j^*F)$, with transition maps given by inverse image. Their limit computes $\RHom_Q(G,F)$ by the sheaf descent proof of \cref{thm:wrapped-descent}. The augmentation is consequently an equivalence by Yoneda. This argument works after any base change by an analytic map of manifolds for which the pulled-back submersion is used.

The terms for the constant sheaf have another description. Let $A_r=\R r_*\bfk_E$, with its unital cochain algebra structure. The product of the pullbacks from each factor gives a natural map
\[
 A_r^{\otimes(j+1)}\longrightarrow\R(r_j)_*\bfk_{E_j}.
\]
It is an equivalence by proper base change and the K\"unneth isomorphism over $\kk$ on each fibre. Under these identifications, each face pullback inserts the unit and each degeneracy pullback multiplies two adjacent factors. For the latter, repeating a coordinate is the fibrewise diagonal, and restriction of an external product to the diagonal is the cup product. This also proves compatibility with the cosimplicial maps at the enhanced level, by naturality of external and internal products. Thus $\bfk_Q$ is the totalization of the cosimplicial tensor powers of $A_r$ under its unit. Keeping only the first term would instead give $A_r$.

Over a domain on which $r$ has a section, evaluation at that section supplies an augmentation $A_r\to\bfk_Q$. In a local cochain model the contraction of the augmented alternating-face complex is evaluation in the first factor. If $s$ denotes the insertion of the section as first coordinate and $d_i$ omits the $i$-th coordinate, then $d_0s=\mathrm{id}$ and $d_i s=s d_{i-1}$ for $i>0$. Pulling back shows that the alternating sum of faces and the extra codegeneracy satisfy the contracting homotopy identity. This is the cochain form of the local categorical argument.

\subsection{Ambient wrapped morphisms and a Gysin triangle}

Write $\mathcal P=\mathcal D_\Lambda(Q)^{\mathrm c}$. The comparison functor $r^*$ lifts an object to the first ambient cotangent category. Its image has the following mapping complexes, viewed as a $\mathcal P$-bimodule by restriction along $r^*$ on both variables.

\begin{theorem}\label{thm:ambient-morphisms}
There is a natural equivalence of bimodules
\begin{equation}\label{eq:ambient-morphisms}
 \RHom_{E}(r^*G,r^*F)\simeq\RHom_Q(G,F\otimes A_r),
 \qquad G,F\in\mathcal P .
\end{equation}
If $u:G\to F\otimes A_r$ and $v:F\to H\otimes A_r$ represent two ambient morphisms, their composite is represented by
\[
 G\xrightarrow{u} F\otimes A_r
  \xrightarrow{v\otimes\mathrm{id}} H\otimes A_r\otimes A_r
  \xrightarrow{\mathrm{id}\otimes\mu} H\otimes A_r,
\]
where $\mu$ is the cochain multiplication of $A_r$. These formulas describe the enhanced composition. The map from a reduced mapping complex to \eqref{eq:ambient-morphisms} uses the unit of $A_r$.

If $r:S(V)\to Q$ is the unit sphere bundle of an oriented real vector bundle of rank $d+1\ge2$, there is a fibre sequence of bimodules
\begin{equation}\label{eq:ambient-gysin}
 \RHom_Q(G,F)[-d-1]
 \xrightarrow{\, e(V)\,}\RHom_Q(G,F)
 \longrightarrow\RHom_E(r^*G,r^*F).
\end{equation}
Here $e(V)$ acts by the natural map $F[-d-1]\to F$ given by tensoring the Euler class with $F$. Equivalently, there is a Gysin exact sequence with maps given by restriction, integration along the sphere fibre, and the action of the Euler class.
\end{theorem}
\begin{proof}
Adjunction identifies the mapping complex with $\RHom_Q(G,\R r_*r^*F)$, and the projection formula identifies the monad $\R r_*r^*$ with $(-)\otimes A_r$. Its unit is the tensor of the sheaf unit. Its multiplication is induced by the counit $r^*\R r_*\to\mathrm{id}$. In the projection formula, the multiplication on $A_r$ is the lax monoidal map $\R r_*\bfk_E\otimes\R r_*\bfk_E\to\R r_*\bfk_E$, adjoint to the product of the two counits with values in $\bfk_E$. Applying the projection formula with a factor $F$ then identifies multiplication of the monad with $\mathrm{id}_F\otimes\mu$. This identification is coherent: the action and product maps are mates of the same iterated counits under the monoidal functor $r^*$. For each number of factors their composites are the products of that many counits. Composition under the adjunction is the resulting monad composition, which proves the displayed description and its compatibility with the bimodule structures.

For the sphere bundle we recall the relative cohomology triangle for the disk bundle $D(V)$ and its sphere boundary, pushed to $Q$. The Thom isomorphism identifies the first term with $\bfk_Q[-d-1]$. Contraction of the disk fibres identifies the middle term with $\bfk_Q$, and the boundary term is $A_r$. Pullback to the zero section identifies the first arrow with the Euler class. Tensoring this triangle with $F$ and mapping out of $G$ gives \eqref{eq:ambient-gysin}, naturally in both variables. The map with target $\RHom_Q(G,F)[-d]$ uses the Thom normalization of integration along the sphere fibres.
\end{proof}

Under microlocal Morse theory these are ambient stopped wrapped mapping complexes, with the inputs of the wrapped morphism reversed by the opposite-category convention. For the empty stop and the constant sheaf on a closed base they specialize to the usual comparison of the cochains of the zero sections. The bimodule statement applies equally to wrapped objects with infinite-dimensional sheaf stalks.

There is also an endofunctor comparison for the unresolved gauge kernel. Let $i_1:E_1\hookrightarrow E\times E$ and $T(B)=\R(p_1)_*p_0^*B$ be the transform of $(i_1)_*\bfk_{E_1}$. Proper base change gives $T=r^*\R r_*$, so the same projection formula gives $T^2(B)\simeq T(B)\otimes r^*A_r$. The convolution square of the kernel is $(i_1)_*r_1^*A_r$, since forgetting the middle representative of $E_2$ is a base change of $r$. If a fibre has total cohomology dimension $c>1$, then on $\bfk_E$ the two transforms have stalk cohomology dimensions $c$ and $c^2$ over that fibre. If the unit $\bfk_Q\to A_r$ is an equivalence, then $r^*$ is fully faithful and the comonad $T$ is idempotent. This follows from the adjunction unit and holds, for instance, for $\kk$-acyclic fibres.

For the fibrewise-additive presentation the unresolved ternary kernel gives, on $r^*A,r^*B$, the output
\[
 \R(p_2)_*(p_0^*r^*A\otimes p_1^*r^*B)
  \simeq r^*(A\otimes B\otimes A_r^{\otimes2}),
\]
where $p_i:E_2\to E$ selects the specified representative. The two cochain factors are those of the two input fibres, by proper base change and K\"unneth. Resolving the input representatives by their full nerves in \cref{sec:cotangent-groupoids} removes these auxiliary factors.

\section{The Amitsur exponent and finite-stage morphisms}\label{sec:descent-depth}

The compactness argument uses the Adams tower for $A_r$ in the sense of Mathew--Naumann--Noel. Its description by the Amitsur construction \cite[Proposition~2.14]{MNN} identifies the finite stages of the \v{C}ech comparison. We apply this description to the fibre cochain algebra and identify the resulting filtration on wrapped morphisms.

\begin{theorem}\label{thm:descent-depth}
Use the notation of \cref{lem:nilpotent-gauge-fibre}. For any $F\in\mathcal D_\Lambda(Q)$ and $N\ge1$ there is a natural fibre sequence
\begin{equation}\label{eq:truncated-descent}
 F\otimes J_r^{\otimes N}\xrightarrow{\mathrm{id}\otimes\alpha^{\otimes N}}F
 \longrightarrow
 \Tot_{[j]\in\Delta_{\le N-1}}\R(r_j)_*r_j^*F .
\end{equation}
The right-hand term is the partial totalization of the full cosimplicial object of the large category, including degeneracies. The augmentation admits a retraction whenever $N(b+1)>d_Q$. If $r:S(V)\to Q$ is the unit sphere bundle of an oriented real vector bundle $V$ of rank $d+1\ge2$, then for the constant sheaf the augmentation admits a retraction exactly when $e(V)^N=0$ in $H^{N(d+1)}(Q;\kk)$.
\end{theorem}
\begin{proof}
Proper base change, the projection formula, and fibrewise K\"unneth identify the cosimplicial object with $F\otimes A_r^{\otimes(j+1)}$, with cofaces inserting the unit and codegeneracies multiplying adjacent factors. In \cref{sec:cohomological-descent} these identifications were proved on the constant object, and the projection formula gives them naturally for any $F$.

By the cubical description of finite Amitsur totalizations \cite[Proposition~2.14]{MNN}, the partial totalization is the limit of the punctured $N$-cube obtained by tensoring $N$ copies of the unit map $\bfk_Q\to A_r$ and then tensoring each vertex by $F$. The comparison from $F$ is the map from the initial vertex. The total fibre of this cube is $F\otimes J_r^{\otimes N}$. Indeed, successive fibres in the $N$ directions compute the total fibre, and tensor product is exact separately. The map to the initial vertex is $\mathrm{id}\otimes\alpha^{\otimes N}$. This proves \eqref{eq:truncated-descent}. The splitting in the range $N(b+1)>d_Q$ follows from \cref{lem:nilpotent-gauge-fibre}.

For the sphere bundle, the Thom triangle used in \cref{thm:ambient-morphisms} gives $J_r\simeq\bfk_Q[-d-1]$ and identifies $\alpha$ with $e(V)$. The tensor power of this map represents the cup power $e(V)^N$. In a stable category the augmentation in a fibre sequence admits a retraction precisely when its preceding map is nullhomotopic. Applying this to $F=\bfk_Q$ proves the claim.
\end{proof}

For compact objects $G,F\in\mathcal D_\Lambda(Q)^{\mathrm c}$, adjunction gives
\begin{equation}\label{eq:wrapped-mapping-depth}
 \RHom\Bigl(G,\Tot_{\le N-1}\R(r_j)_*r_j^*F\Bigr)
 \simeq \Tot_{\le N-1}\RHom_{E_j}(r_j^*G,r_j^*F).
\end{equation}
Each cosimplicial term on the right is a mapping complex between compact objects by \cref{lem:wrapped-adjoints}. These are ambient wrapped Floer mapping complexes in the opposite-category convention of \cite{GPSMorse}. This formula uses the degeneracies on the particular objects pulled back from downstairs. They take these objects to compact objects even when the degeneracy does not preserve the whole compact category. The finite-stage retraction concerns an augmentation of complexes. Reconstruction of the category uses the limit in \eqref{eq:wrapped-descent}.

In the terminology of \cite[Proposition~4.14]{MNN}, the kernel of $r^*$ is the ideal of $A_r$-null maps. Indeed $\R r_*r^*u\simeq u\otimes A_r$ by the projection formula. Conversely, if $u\otimes A_r=0$, then after pullback the splitting of the unit on $E$ exhibits $r^*u$ as a retract of the zero map. The splitting comes from the diagonal section of $E\times_Q E\to E$. The following identifies the entire filtration, including its factorization through compact objects.

\begin{corollary}\label{cor:invisible-ideal}
In the homotopy category of $\mathcal D_\Lambda(Q)^{\mathrm c}$, let $\mathcal I_r$ be the ideal of morphisms sent to zero by $r^*$. The morphisms killed by the mapping-complex augmentation \eqref{eq:wrapped-mapping-depth} through degree $N-1$ are exactly $\mathcal I_r^N$. Thus every composite of $N$ invisible morphisms is zero if $N(b+1)>\dim Q$. The same assertions hold for morphisms of arbitrary degree by shifting objects.
\end{corollary}
\begin{proof}
By \eqref{eq:truncated-descent}, the kernel at stage $N$ consists of the maps factoring through
\[
  F\otimes J_r^{\otimes N}\xrightarrow{\mathrm{id}\otimes\alpha^{\otimes N}}F .
\]
In particular, every map $u:G\to F$ in $\mathcal I_r$ lifts to $G\to F\otimes J_r$. For a string of $N$ such maps, tensor the lift of the $i$-th map by $J_r^{\otimes(i-1)}$ and compose the lifts in order. Naturality of $\mathrm{id}\otimes\alpha$ gives a factorization through $F\otimes J_r^{\otimes N}$. Finite sums of these composites have the same property.

Conversely, the map $r^*\alpha$ vanishes. Indeed, base change to $E$ gives the submersion $E\times_Q E\to E$, whose diagonal section splits the pullback of $\bfk_Q\to A_r$. Its fibre map is therefore nullhomotopic. Each arrow $F\otimes J_r^{\otimes k}\to F\otimes J_r^{\otimes(k-1)}$ in the tower thus belongs to $\mathcal I_r$. Each intermediate object is compact by dualizability of $J_r$. Composing the first of the $N$ arrows with the given factorization map yields a composite of $N$ invisible morphisms between compact objects. The nullity of $\alpha^{\otimes N}$ implies $\mathcal I_r^N=0$, in particular in the dimension range of \cref{lem:nilpotent-gauge-fibre}.
\end{proof}

For an oriented sphere bundle over a closed base with empty stop, the least $N\ge1$ with $\mathcal I_r^N=0$ is the least $N$ with $e(V)^N=0$. One direction is the factorization through $\mathrm{id}\otimes\alpha^{\otimes N}$. For the converse, any nonzero $e(V)^N$ gives a morphism between shifts of the constant sheaf in $\mathcal I_r^N$. The constant sheaf is compact by \cref{lem:wrapped-adjoints} for $Q\to\pt$.

\subsection{Fibrewise joins and module sectional category}

By \cite[Definition~3.18]{Mathew}, a commutative algebra is descendable if its thick tensor ideal contains the unit. The algebra $A_r$ is descendable in $\mathcal D(Q)$. The successive cofibres of the Adams tower of the unit are $J_r^{\otimes j}\otimes A_r$. When $\alpha^{\otimes N}=0$, the unit is a retract of its cofiber, which belongs to that thick tensor ideal. Such an $N$ exists by \cref{lem:nilpotent-gauge-fibre}.

Write $\operatorname{exp}_{\kk}(r)=\exp_{A_r}(\bfk_Q)$ for the least $N\ge1$ for which $\alpha^{\otimes N}=0$, in the sense of \cite[Definition~4.8]{MNN}. We use the unreduced Schwarz genus $\operatorname{secat}(r)$, the least number of opens covering $Q$ on each of which $r$ admits a continuous section. We set it to infinity if there is no finite cover. The $N$-fold fibrewise join is denoted by $p_N:Y_N=E^{*_Q N}\to Q$. It is the quotient of $E^{\times_Q N}\times\Delta^{N-1}$ in which a representative with zero barycentric weight is omitted. Local triviality of $r$ makes $p_N$ a locally trivial bundle with compact fibres, hence proper. Its fibre is the $N$-fold join of a smooth compact fibre of $r$. The fibres have the homotopy type of finite CW complexes. The classical join criterion of Schwarz says that $\operatorname{secat}(r)\le N$ exactly when $p_N$ has a section \cite{Schwarz}, also recalled in \cite[Section~2]{FGKV}.

\begin{figure}[tbp]
\centering
\begin{tikzpicture}[diagram text,x=1cm,y=1cm]
 \node[diagram box] (left) at (0,0) {$E$};
 \node[diagram box] (middle) at (4.6,0) {$E\times_Q E\times[0,1]$};
 \node[diagram box] (right) at (9.2,0) {$E$};
 \draw[diagram arrow,descentblue] (middle) -- node[above] {$t=0,\ \mathrm{pr}_1$} (left);
 \draw[diagram arrow,descentblue] (middle) -- node[above] {$t=1,\ \mathrm{pr}_2$} (right);
\end{tikzpicture}
\caption{The two-fold fibrewise join. At either endpoint of the cylinder, only the entry with nonzero weight is retained. The opens where one of the weights is positive retract over $Q$ to the corresponding end copy of $E$. Their intersection retracts to $E\times_Q E$.}
\label{fig:fibrewise-join}
\end{figure}
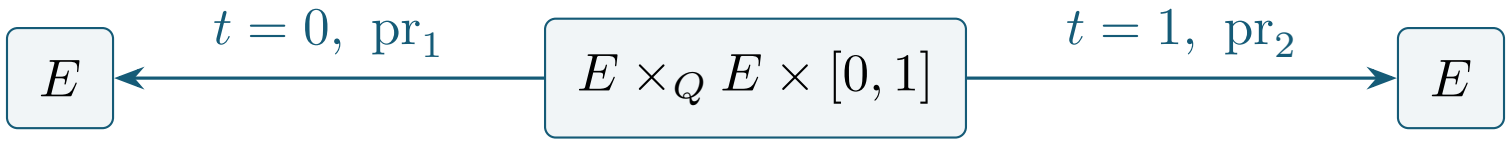

\begin{proposition}\label{prop:join-totalization}
For every $N\ge1$, there is a natural equivalence in $\mathcal D(Q)$
\begin{equation}\label{eq:join-totalization}
 \R (p_N)_*\bfk_{Y_N}
 \ \simeq\
 \Tot_{[j]\in\Delta_{\le N-1}}\R (r_j)_*\bfk_{E_j},
\end{equation}
compatible with the unit from $\bfk_Q$. In particular $\operatorname{exp}_{\kk}(r)$ is the least $N$ for which the join unit admits a retraction in $\mathcal D(Q)$.
\end{proposition}
\begin{proof}
Let $U_i\subset Y_N$ be the open where the $i$th weight is positive. For a nonempty subset $S\subseteq\{1,\ldots,N\}$ put $U_S=\bigcap_{i\in S}U_i$ and let $E_S=E^{\times_Q S}$ with projection $r_S$ to $Q$. The map $U_S\to E_S$ forgets the entries outside $S$ and all the weights. Its section uses the barycentre of the face indexed by $S$. Linearly moving the weights to that barycentre gives a homotopy over $Q$ from the identity to the composite with this section. All entries in $S$ retain positive weight during the homotopy, so it stays in $U_S$. The forgetful maps commute with the inclusions $U_T\subset U_S$ for $S\subseteq T$ and the projections $E_T\to E_S$.

Let $u_S:U_S\to Q$ be the restriction of $p_N$. The forgetful map induces an equivalence $\R(r_S)_*\bfk_{E_S}\to\R(u_S)_*\bfk_{U_S}$. Indeed, over each sufficiently small product chart on $Q$, the deformation retraction gives an equivalence on cochains over that chart, which computes the map of stalks. These maps give an equivalence of diagrams indexed by the nonempty subsets, with morphisms given by inclusion. Iterated Mayer--Vietoris for the finite open cover $\{U_i\}$ computes the pushforward of the join as the limit of this diagram. By proper base change and the product-of-pullbacks identification in \cref{sec:cohomological-descent}, the term for $S$ is $A_r^{\otimes |S|}$, with the transition inserting units in the missing positions. This is the punctured $N$-cube computing the partial Amitsur totalization \cite[Proposition~2.14]{MNN}. All comparison maps are induced by restriction of constant sheaves, so the equivalence identifies the units. The last assertion follows from \eqref{eq:truncated-descent} with $F=\bfk_Q$.
\end{proof}

For $E=S(V)$, the map from join coordinates $(v_i,t_i)$ to $(\sqrt{t_i}v_i)_i$ identifies $Y_N$ with $S(V^{\oplus N})$. For oriented $V$ this identifies the join obstruction with the Euler power $e(V)^N$ in \cref{thm:descent-depth}. A section of $p_N$ gives a retraction of its unit by restriction to the section. Thus $\operatorname{exp}_{\kk}(r)\le \operatorname{secat}(r)$. The join interpretation also compares the exponent with the module sectional category introduced by Fern\'andez Su\'arez--Ghienne--Kahl--Vandembroucq \cite[Definition~5.1, p.~134]{FGKV}. This definition uses the topological fibrewise join of a fibration over an arbitrary base. In their reduced convention, $\operatorname{msecat}(r)$ is the least $m\ge0$ for which
\[
 A_{\mathrm{PL}}(Q)\longrightarrow A_{\mathrm{PL}}(Y_{m+1})
\]
has a retraction in the derived category of $A_{\mathrm{PL}}(Q)$-modules. Here $A_{\mathrm{PL}}$ denotes the Sullivan algebra of rational polynomial forms. The computation by iterated algebraic joins assumes that both spaces of the original fibration are simply connected and of finite type \cite[Theorem~5.4, p.~135]{FGKV}. For the related relative Sullivan model formulation in the simply connected setting, see \cite[Definition~4.1]{Carrasquel}.

\begin{corollary}\label{cor:msecat}
For rational coefficients,
\[
 \operatorname{msecat}(r)+1\ \le\ \operatorname{exp}_{\mathbb Q}(r).
\]
There is equality when $Q$ is simply connected.
\end{corollary}
\begin{proof}
Applying derived global sections to the join unit gives the map
\[
 C^*(Q;\mathbb Q)\longrightarrow C^*(Y_N;\mathbb Q)
\]
in the category of modules over $C^*(Q;\mathbb Q)$. The module action arises by precomposition on $\RHom_Q(\underline{\mathbb Q}_Q,-)$. By the adjunction with $p_N^*$, this action on $C^*(Y_N;\mathbb Q)$ is via cochain pullback. The natural zigzag of quasi-isomorphisms of rational cochain algebras in \cite[Corollary~10.10]{FHT} identifies this module map with $A_{\mathrm{PL}}(p_N)$, up to equivalence of the derived module categories. This proves the inequality.

For the converse, write $B_N=\R(p_N)_*\underline{\mathbb Q}_{Y_N}$. The local bundle charts and proper base change show that $B_N$ is locally constant with bounded, finite-dimensional cohomology sheaves. If $Q$ is simply connected, all these cohomology sheaves are finite sums of the constant sheaf. A finite Postnikov tower therefore puts $B_N$ in the thick subcategory generated by $\underline{\mathbb Q}_Q$. Derived global sections are fully faithful on this thick subcategory. For maps out of the generator, the comparison reduces to the free-module adjunction over $C^*(Q;\mathbb Q)=\RHom_Q(\underline{\mathbb Q}_Q,\underline{\mathbb Q}_Q)$. Exactness then extends full faithfulness to shifts, finite cofibres and retracts of the generator. Thus a module retraction lifts to a sheaf retraction. By \cref{prop:join-totalization}, the least such $N$ is $\operatorname{exp}_{\mathbb Q}(r)$, and the reduced join index is $N-1$.
\end{proof}

\subsection{Local coefficients and sectional-category weights}

We compare the sheaf exponent with injectivity tests on the joins. With constant coefficients the least $N$ for which $p_N^*$ is injective on cohomology is $1+\operatorname{wgt}(r;\kk)$ in the reduced convention of \cite{Grant}. This is the join version of the class weight of Farber--Grant \cite[Section~2]{FarberGrant}. For a nonzero class $x\in H^*(Q;\mathcal L)$, the condition that $x$ pull back to zero along every map from a paracompact space with pulled-back genus at most $N$ is equivalent to $p_N^*x=0$. A section of the pulled-back join gives a lift of the map to $Y_N$. Conversely $p_N$ itself has pulled-back genus at most $N$, by the canonical section of its pulled-back join. This reasoning also applies to local coefficients. The classical cup-product lower bound on genus allows any commutative coefficient ring and local systems \cite[Section~1]{Grant}. Over a cover by $N$ section domains, each class killed by pullback vanishes on each domain and can be lifted to a relative class for one domain. The product of $N$ such lifts takes values in cohomology relative to the union of the domains, which is zero.

Let $w_{\kk}^{\mathrm{loc}}(r)$ be the least $N\ge1$ for which
\[
 p_N^*:H^*(Q;\mathcal L)\longrightarrow H^*(Y_N;p_N^*\mathcal L)
\]
is injective for every finite-rank ordinary $\kk$-local system $\mathcal L$. Let $c_{\kk}^{\mathrm{loc}}(r)$ be the supremum of the lengths of nonzero cup products of classes killed by $r^*$, allowing each factor its own finite-rank local system and taking coefficients in their tensor product. A product of length zero is allowed. For a graded ideal $I$ write $\operatorname{nil}(I)=\min\{N\ge1:I^N=0\}$.

\begin{theorem}\label{thm:schwarz}
Under the hypotheses of \cref{thm:wrapped-descent},
\begin{equation}\label{eq:schwarz}
 \operatorname{nil}\ker\!\bigl(r^*:H^*(Q;\kk)\to H^*(E;\kk)\bigr)
 \ \le\ c_{\kk}^{\mathrm{loc}}(r)+1
 \ \le\ w_{\kk}^{\mathrm{loc}}(r)
 \ \le\ \operatorname{exp}_{\kk}(r)
 \ \le\ \operatorname{secat}(r).
\end{equation}
If one tests $p_N^*$ on degree-zero hypercohomology for every locally constant perfect complex of coefficients, the least injective stage is exactly $\operatorname{exp}_{\kk}(r)$.
\end{theorem}
\begin{proof}
The first inequality uses constant coefficients. For the second, a class $x_i\in H^{q_i}(Q;\mathcal L_i)$ killed by $r^*$ is a map $\bfk_Q[-q_i]\to\mathcal L_i$ with null composite to $\mathcal L_i\otimes A_r$, by adjunction and the projection formula. It therefore factors through $\mathcal L_i\otimes J_r$. Tensoring $N$ such factorizations shows that the cup product factors through $\mathrm{id}_{\otimes_i\mathcal L_i}\otimes\alpha^{\otimes N}$. Its pullback to $Y_N$ is zero since this map precedes the join unit in the fibre sequence \eqref{eq:truncated-descent}, via \cref{prop:join-totalization} and the projection formula. If $p_N^*$ is injective for all the indicated coefficients, every such product is zero. This proves $c_{\kk}^{\mathrm{loc}}(r)+1\le w_{\kk}^{\mathrm{loc}}(r)$.

If the join unit splits, its tensor with any coefficient complex also splits. The projection formula for the proper map $p_N$ gives injectivity on hypercohomology of all such coefficients. This proves the third inequality, and the Schwarz criterion gives the last.

If the join unit fails to split, then $\alpha^{\otimes N}\ne0$ by \eqref{eq:truncated-descent}. Set $\mathcal L=(J_r^{\otimes N})^\vee$, a locally constant perfect complex. By duality $\alpha^{\otimes N}$ defines a nonzero class in $\mathbb H^0(Q;\mathcal L)$. It maps to zero on $Y_N$ because its composite with the join unit is zero. This proves the converse in the test with derived coefficients.
\end{proof}

Taking every coefficient system trivial in the product argument gives the ordinary lower bound for the injectivity threshold $1+\operatorname{wgt}(r;\kk)$. That threshold is at most $w_{\kk}^{\mathrm{loc}}(r)$ and hence at most $\operatorname{exp}_{\kk}(r)$. In the wrapped interpretation, the exponent controls all compact morphism complexes as in \eqref{eq:wrapped-mapping-depth}, including complexes with local-system coefficients.

\begin{corollary}\label{cor:sharp-hopf}
For the Hopf circle bundle $S^{2\ell+1}\to\mathbb{CP}^{\ell}$ with $\ell\ge1$, all the terms in \eqref{eq:schwarz} equal $\ell+1$, which also attains the dimension bound of \cref{thm:descent-depth}. With empty stops, for each $1\le N\le\ell$ a nonzero wrapped morphism on the reduced side maps to zero through degree $N-1$.
\end{corollary}
\begin{proof}
The Euler class $e$ generates $H^2(\mathbb{CP}^\ell;\kk)$, lies in the kernel of $r^*$, and has $e^\ell\ne0$. The $\ell+1$ standard affine charts trivialize the Hopf bundle. The two ends of \eqref{eq:schwarz} now agree, forcing equality throughout. For the dimension bound use $d_Q=2\ell$ and $b=1$. For the morphism claim, take $e^N:\bfk_Q[-2N]\to\bfk_Q$ and use \eqref{eq:truncated-descent}. Its composite with the augmentation is zero. The constant sheaf and its shifts are compact in the empty-stop category by \cref{lem:wrapped-adjoints} for $Q\to\pt$.
\end{proof}

\begin{example}[Strictness of the genus bound]\label{ex:twistor}
For the twistor projection $r:\mathbb{CP}^3\to\mathbb{HP}^1=S^4$, which sends a complex line to its quaternionic span, the fibre is $\mathbb{CP}^1$ \cite{Twistor}. The hyperplane class $h$ of $\mathbb{CP}^3$ restricts to a generator on every fibre. The unit together with the map $\bfk_Q[-2]\to A_r$ adjoint to $h$ gives
$\bfk_Q\oplus\bfk_Q[-2]\xrightarrow{\sim}A_r$ by proper base change and the fibre cohomology. Thus $\operatorname{exp}_{\kk}(r)=1$ and $r^*$ is injective on cohomology. A section would pull $h$ back to zero because $H^2(S^4;\kk)=0$. It would then pull $h^2$ back to zero, which is impossible since $r^*$ sends a generator of $H^4(S^4;\kk)$ to a nonzero multiple of $h^2$. The two complements of the poles in $S^4$ trivialize the bundle. Hence $\operatorname{secat}(r)=2$.
\end{example}

\begin{example}[The Euler obstruction with local coefficients]\label{ex:twisted}
Over $\kk=\mathbb Q$, let $r:S(T\mathbb{RP}^2)\to\mathbb{RP}^2$ be the unit tangent circle bundle and let $\mathcal L_{\mathrm{or}}$ be the orientation local system of $T\mathbb{RP}^2$. The Thom argument of \cref{thm:ambient-morphisms} with its orientation local system gives $J_r\simeq \mathcal L_{\mathrm{or}}[-2]$ and identifies $\alpha$ with the twisted Euler class in $H^2(\mathbb{RP}^2;\mathcal L_{\mathrm{or}})$, since $\mathcal L_{\mathrm{or}}^\vee\simeq\mathcal L_{\mathrm{or}}$. Its pullback to the orientation double cover is the ordinary Euler class of $TS^2$, with Euler number $2$. The twisted class is therefore nonzero, and its pullback to the sphere bundle vanishes since the pulled-back tangent bundle admits the tautological section. Its underlying map between compact objects of the empty-stop category is $J_r\to\bfk_Q$, killed by pullback to $E$ by the diagonal splitting.

The ordinary rational cohomology of the base is concentrated in degree zero and $r^*$ is injective there. The constant-coefficient term of \eqref{eq:schwarz} is therefore $1$. The twisted Euler class gives $c_{\mathbb Q}^{\mathrm{loc}}(r)+1\ge2$. By the dimension bound $\operatorname{exp}_{\mathbb Q}(r)\le2$, so the local-coefficient bound detects the full exponent.

To compute $\operatorname{msecat}(r)$, choose a point $b:\pt\to\mathbb{RP}^2$ and a lift $i:\pt\to S(T\mathbb{RP}^2)$ with $r\circ i=b$. Put $A=A_{\mathrm{PL}}(\mathbb{RP}^2)$ and give $\mathbb Q$ its $A$-module structure via $b^*$. The map $b^*:A\to\mathbb Q$ is a quasi-isomorphism, and $i^*\circ A_{\mathrm{PL}}(r)=b^*$. Hence $(b^*)^{-1}\circ i^*$ retracts $A_{\mathrm{PL}}(r)$ in the derived category of $A$-modules. This is the test at $m=0$ in \cite[Definition~5.1]{FGKV}. In particular $\operatorname{msecat}(r)+1=1<2=\operatorname{exp}_{\mathbb Q}(r)$.
\end{example}

\section{Bounded cotangent-brane descent}\label{sec:cech}

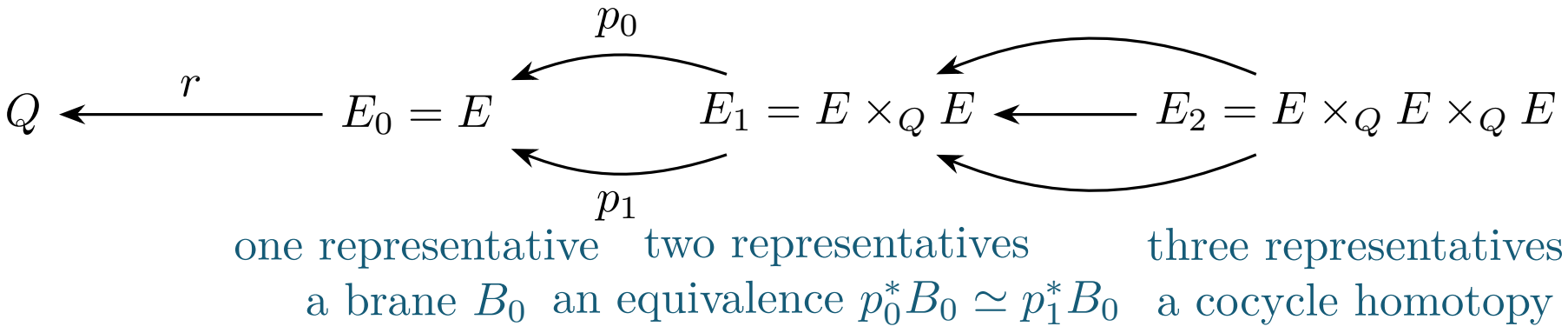
\begin{figure}[tbp]
\centering
\begin{tikzpicture}[diagram text,x=1cm,y=1cm]
 \node (q) at (0,0) {$Q$};
 \node (e) at (3,0) {$E_0=E$};
 \node (p) at (6.2,0) {$E_1=E\times_Q E$};
 \node (t) at (10.15,0) {$E_2=E\times_Q E\times_Q E$};
 \draw[diagram arrow] (e) -- node[above] {$r$} (q);
 \draw[diagram arrow] (p) to[bend right=20] node[above] {$p_0$} (e);
 \draw[diagram arrow] (p) to[bend left=20] node[below] {$p_1$} (e);
 \draw[diagram arrow] (t) to[bend right=22] (p);
 \draw[diagram arrow] (t) -- (p);
 \draw[diagram arrow] (t) to[bend left=22] (p);
 \node[text=descentblue,align=center] at (3,-1.23) {one representative\\a brane $B_0$};
 \node[text=descentblue,align=center] at (6.2,-1.23) {two representatives\\an equivalence $p_0^*B_0\simeq p_1^*B_0$};
 \node[text=descentblue,align=center] at (10.15,-1.23) {three representatives\\a cocycle homotopy};
\end{tikzpicture}
\caption{The first three levels of the \v{C}ech nerve. Only the face maps are drawn. They forget an entry and induce functors in the opposite direction on branes. Degeneracy maps repeat entries.}
\label{fig:nerve}
\end{figure}

Let $r:E\to Q$ be a surjective real analytic submersion of compact manifolds, with possibly disconnected fibres. Write $\Sh(Z)$ for the enhanced category of bounded subanalytically constructible complexes with finite-dimensional stalk cohomology, over $\mathbb C$. For compact $Z$, microlocalization gives the equivalence
\begin{equation}\label{eq:nz}
  \mu_Z:\Sh(Z)\xrightarrow{\sim}\cB(T^*Z)
\end{equation}
with the idempotent-complete stable cotangent-brane category \cite{NZ,Nadler}. For each nerve map $a:Z'\to Z$, inverse image is the transform by the constant sheaf on its graph, extended by zero. Its transport under $\mu$ is the cotangent graph functor, with kernel supported on $\{(a(z'),\xi;z',(\dd a_{z'})^*\xi)\}$ in $\ov{T^*Z}\times T^*Z'$ \cite[Example~5.2.1, Proposition~5.3.1 and Example~5.3.2]{Nadler}. All inverse images in the nerve preserve bounded constructibility. The degree-zero brane, its equivalence over pairs, and the higher compatibilities form an object of the totalization (\cref{fig:nerve}).

\begin{theorem}\label{thm:cech}
Inverse image induces an equivalence $\Sh(Q)\simeq\Tot_{[j]\in\Delta}\Sh(E_j)$. Under \eqref{eq:nz} it gives
\begin{equation}\label{eq:cech}
 \cB(T^*Q)\xrightarrow{\sim}\cF^{\mathrm{desc}}_{\cR}(r)
        :=\Tot_{[j]\in\Delta}\cB(T^*E_j).
\end{equation}
This equivalence is symmetric monoidal for the cotangent tensor products. Its degree-$j$ functor is the graph functor of $r_j$.
\end{theorem}
\begin{proof}
Apply the unbounded sheaf descent comparison in the proof of \cref{thm:wrapped-descent}. Local analytic sections recover the descended sheaf on their domains by pullback of its degree-zero term, proving constructibility. Surjectivity of $r$ detects the uniform cohomological bounds and finite-dimensionality of the stalks. This restricts descent to the stated subcategories. Inverse image is symmetric monoidal for the derived sheaf tensor, which is $\Delta_Z^*(A\boxtimes B)$ on $Z$ with unit $\bfk_Z$. The conormal to the small diagonal gives fibrewise addition under microlocalization and $\bfk_Z$ gives the zero section \cite[Proposition~4.2.1]{Pascaleff}. The levelwise tensor and its coherences therefore transport through \eqref{eq:nz}. In the fibrewise-additive presentation the degree-zero unit is supported on $L_1$.
\end{proof}

\begin{corollary}\label{cor:mapping}
For $A,B\in\Sh(Q)$ the mapping complex satisfies
\begin{equation}\label{eq:mapping}
  \RHom_{\Sh(Q)}(A,B)
    \simeq \Tot_{[j]\in\Delta}\RHom_{\Sh(E_j)}(r_j^*A,r_j^*B).
\end{equation}
For the unit this is the descent formula for the cochain algebra of $Q$. Pullback along a refinement $E'\to E$ over $Q$ that is a proper real analytic surjective submersion induces a monoidal equivalence of the two totalizations under the same hypotheses.
\end{corollary}
\begin{proof}
Mapping complexes in a limit are computed by the corresponding limit. For the unit the level complexes are cochains, with composition given by cup product. The two comparison functors from $\Sh(Q)$ commute with pullback along the refinement at every level.
\end{proof}

\section{Convolution for cotangent groupoid presentations}\label{sec:cotangent-groupoids}

The preceding construction of the underlying category only used $r$ and $L_2$. We now give a product for a class of cotangent reductions with nonzero base Poisson tensor. The formula describes how to use $L_3$ together with the nerve on its input legs.

\subsection{The reduced multiplication kernel}

Let $Q\rightrightarrows M_Q$ be a real analytic Lie groupoid with compact Hausdorff arrow manifold $Q$, analytic structure maps, unit $u:M_Q\hookrightarrow Q$, and multiplication $m_Q:Q^{(2)}\to Q$. Use $a,b$ for the two factors of a composable pair, in the order $s(a)=t(b)$. The cotangent groupoid $H=T^*Q\rightrightarrows A^*Q$ is the standard symplectic groupoid over the dual of the Lie algebroid of $Q$ \cite{CDW,Mackenzie}. Its multiplication graph is the conormal to the graph of $m_Q$ with signs reversed on the two input covectors. In fact $(\alpha_a,\beta_b,\gamma_{ab})$ is in the graph precisely when for every $(v,w)\in T_{(a,b)}Q^{(2)}$,
\[
  \alpha_a(v)+\beta_b(w)=\gamma_{ab}(\dd m_Q(v,w)).
\]
The unit manifold is $N^*u(M_Q)$, the annihilator of $\dd u(TM_Q)$ at the units. Let $r:E\to Q$ be a surjective real analytic submersion of compact manifolds with connected fibres, and assume that inversion on $Q$ admits a real analytic involutive lift $\jmath:E\to E$. The antipodal composed with the cotangent lift of $\jmath$ covers cotangent groupoid inversion. Together with the coisotropic $C=(\ker\dd r)^\circ$, this gives a relational presentation by taking the saturated lifts of the structure relations of $H$. Indeed, the cyclic relation is the saturated lift of the reduced cyclic relation and the inversion identity holds on $X$. A composition of lifted structure relations records the equations downstairs, because one can lift every internal arrow. The equations for the unit, saturation, and associativity therefore hold on exterior legs, as in \cref{sec:geometry}. The relations are embedded Lagrangians by \cref{lem:pullback}. The source and target relations on the quotient unit space are induced by the submersions $s_H\circ q$ and $t_H\circ q$.

In the sheaf model, for $A,B\in\Sh(Q)$ put
\begin{equation}\label{eq:reduced-convolution}
 A*B=\R(m_Q)_*\bigl(p_a^*A\otimes p_b^*B\bigr),
 \qquad p_a,p_b:Q^{(2)}\to Q.
\end{equation}
All pushforwards here are proper because the manifolds of composable tuples are closed in powers of the compact arrow manifold. Pullback, exterior product and proper direct image preserve the constructible category in this setting \cite[Chapter~VIII]{KS}. Its unit is $u_*\bfk_{M_Q}$. The kernel is the constant sheaf on the graph of $m_Q$, extended by zero to $Q^3$. Microlocalization gives the corresponding conormal brane as in \cite[Section~5]{Nadler} and \cite[Section~4]{Pascaleff}. The sign reversal on input factors gives the specified support in $\ov H\times\ov H\times H$.

The $k$-fold convolution is the pushforward of the tensor product of the $k$ input sheaves pulled back to $Q^{(k)}$, along the map multiplying all $k$ arrows.
For example, write $p_1:Q^{(2)}\to Q$ for the first input. For the left-associated triple the Cartesian square is
\[
\begin{tikzpicture}[diagram text,baseline=(current bounding box.center),x=1cm,y=1cm]
 \node (tl) at (0,1.24) {$Q^{(3)}$};
 \node (tr) at (4.2,1.24) {$Q^{(2)}$};
 \node (bl) at (0,0) {$Q^{(2)}$};
 \node (br) at (4.2,0) {$Q$};
 \draw[diagram arrow] (tl) -- node[above] {$(a,b,c)\mapsto(a,b)$} (tr);
 \draw[diagram arrow] (tl) -- node[left] {$(a,b,c)\mapsto(ab,c)$} (bl);
 \draw[diagram arrow] (tr) -- node[right] {$m_Q$} (br);
 \draw[diagram arrow] (bl) -- node[below] {$p_1$} (br);
\end{tikzpicture}
\]
since $s(ab)=s(b)$. The right-associated square uses $t(bc)=t(b)$.
To compare a parenthesization with this formula, use the Cartesian squares obtained by recording a partial product while requiring the adjacent arrows to be composable. Proper base change pulls the pushforward of each partial product to the corresponding fibre product, and the projection formula moves the other factors into its integrand. Then composition of direct images gives the $k$-fold formula. To check coherence under refinement of a parenthesization, observe that all the comparison maps are composites of base-change and projection-formula maps for the same iterated Cartesian diagram. Pasting the squares gives the same equivalences, by naturality of adjunction and the monoidal structure. The unit identities are the specializations to $(u(t(a)),a)$ and $(a,u(s(a)))$, each with multiplication equal to the projection to $a$. This gives a unital $E_1$ structure on the small idempotent-complete stable category $\Sh(Q)$. The proper base-change and projection-formula maps here are the coherent maps of the sheaf six operations \cite{Volpe}; they agree under pasting because their mates are the functorial pullback and tensor identifications.

\subsection{Multiplicative microsupports}

Let $\iota:Q^{(2)}\hookrightarrow Q\times Q$ be the inclusion. For a closed conic subset $\Lambda\subset T^*Q$, let $\Sh(Q;\Lambda)$ denote the full bounded constructible subcategory with microsupport in $\Lambda$. Consider the following two conditions.
\begin{enumerate}
\item $\iota$ is noncharacteristic for $\Lambda\times\Lambda$, so $N^*Q^{(2)}$ meets $\Lambda\times\Lambda$ only in zero covectors.
\item $\Lambda$ is closed under cotangent multiplication, meaning that the product of any composable pair in $\Lambda$ belongs to $\Lambda$.
\end{enumerate}

\begin{proposition}\label{prop:multiplicative-stop}
Under these two conditions, convolution \eqref{eq:reduced-convolution} restricts to a bifunctor on $\Sh(Q;\Lambda)$. If $N^*u(M_Q)\subset\Lambda$, it has the unit $u_*\bfk_{M_Q}$ on this category. For a compact Lie group the noncharacteristic condition is automatic.
\end{proposition}
\begin{proof}
The exterior-product estimate bounds the microsupport of $A\boxtimes B$ by $\Lambda\times\Lambda$. The noncharacteristic pullback estimate bounds $\operatorname{SS}(\iota^*(A\boxtimes B))$ by the restrictions of those covectors to $TQ^{(2)}$. The proper direct-image estimate now bounds a covector in $\operatorname{SS}(A*B)$ by an output $\gamma$ with $\dd m_Q^*\gamma=\iota^*(\alpha,\beta)$ for a pair $(\alpha,\beta)$ in $\Lambda\times\Lambda$. The pullbacks are taken at the relevant composable pair. This is precisely the cotangent multiplication equation in \cref{sec:cotangent-groupoids}, so the output lies in $\Lambda$. The three estimates are \cite[Propositions~5.4.1, 5.4.13 and 5.4.4]{KS}. The associativity coherences restrict since the subcategory is full and the product closes on it. The unit sheaf has microsupport $N^*u(M_Q)$ and its unit coherences also restrict. For a Lie group $Q^{(2)}=Q\times Q$.
\end{proof}

The bounded constructible result gives a stop condition for the multiplication kernel. For compact wrapped objects one needs compactness preservation for the stopped kernel on the unbounded categories. One may identify the projected graph kernel with the desired convolution on exterior products and then apply the criterion of \cite[Theorem~5.20, p.~23]{GKLW}. That criterion uses a constructible kernel with perfect stalks, disjointness of its microsupport from the product bound off the zero section, properness of its support over the source, and negative squeezability with bounded energy. The noncharacteristic and multiplication conditions in \cref{prop:multiplicative-stop} give the bounded microsupport estimate. The compactness check for the toric stop in \cref{lem:toric-compact} uses the description of its compact objects.

\subsection{The product computed from the presentation}

\begin{figure}[tbp]
\centering
\begin{tikzpicture}[diagram text,x=1cm,y=1cm]
 \node[diagram box] (in) at (0,1.28) {$E_j\times E_j$};
 \node[diagram box] (d) at (4.5,1.28) {$D_{n,j}$};
 \node[diagram box] (out) at (9.0,1.28) {$E_n$};
 \node (basein) at (0,-0.37) {$Q^{(2)}$};
 \node (z) at (4.5,-0.37) {$Z_n$};
 \node (baseout) at (9.0,-0.37) {$E_n$};
 \draw[diagram arrow] (d) -- node[above] {input projections} (in);
 \draw[diagram arrow] (d) -- node[above] {$\pi_{n,j}$} (out);
 \draw[diagram arrow,descentred] (d) -- node[right] {forget input lifts} (z);
 \draw[diagram arrow] (z) -- (basein);
 \draw[diagram arrow] (z) -- node[above] {$g_n$} (baseout);
 \draw[densely dashed] (out.south) -- node[right] {same output} (baseout.north);
 \node[text=descentblue] at (4.5,-1.10) {$D_{n,\bullet}$ resolves $Z_n$ by choices of input representatives};
\end{tikzpicture}
\caption{Convolution with descent in the two input legs. For a fixed output level $n$, first pull the inputs to $D_{n,j}$, then push forward to $E_n$, and totalize in $j$.}
\label{fig:convolution}
\end{figure}
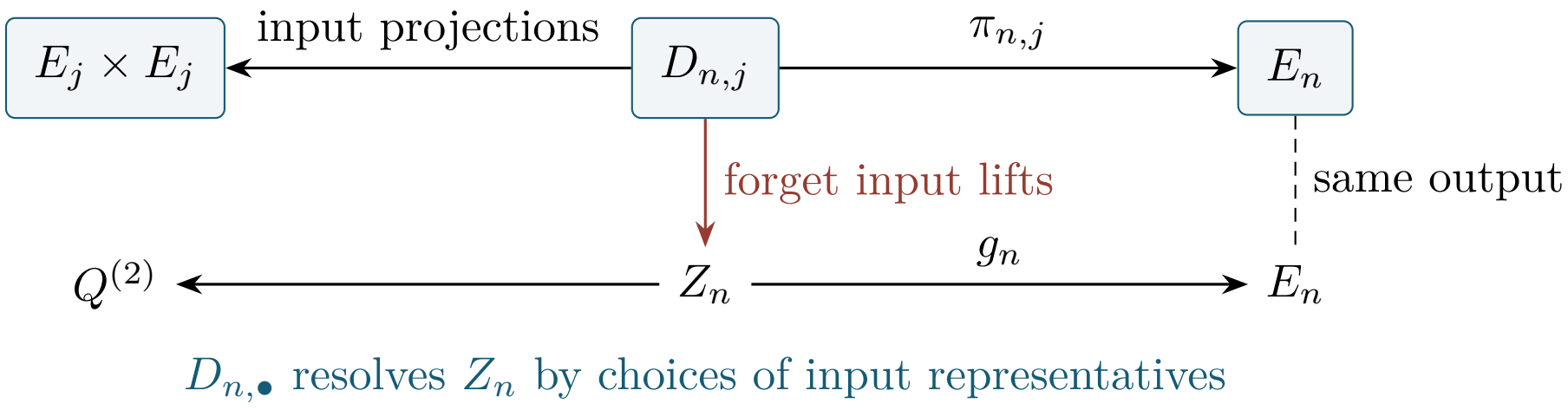

For output level $n$ put
\[
 Z_n=Q^{(2)}\times_{m_Q,Q,r_n} E_n ,
\]
and let $D_{n,j}$ be the space of tuples $(\mathbf e,\mathbf f,\mathbf h)\in E_j\times E_j\times E_n$ with
\[
  (r_j\mathbf e,r_j\mathbf f)\in Q^{(2)},\qquad
  m_Q(r_j\mathbf e,r_j\mathbf f)=r_n\mathbf h .
\]
These spaces are smooth. The space $Z_n$ is a base change of the submersion $r_n$, and forgetting the input lifts $D_{n,j}\to Z_n$ is a base change of $r_j\times r_j$. For $n=j=0$, the lifted multiplication relation is the conormal to $D_{0,0}\subset E^3$ with the signs reversed on the two inputs. To see this, the conormal to an inverse image under the submersion $r^3$ is the pullback of the conormal to the original graph by $(\dd r^3)^*$. The lifted unit is the conormal to $r^{-1}(u(M_Q))$. In particular the spaces $D_{n,j}$ can be formed from the base support of $L_3$ and the relations on the input and output representatives, as in \cref{fig:convolution}. The case of an identity groupoid gives the ternary conormal of \eqref{eq:conormal}.

\begin{theorem}\label{thm:groupoid-descent}
For this relational presentation, its \v{C}ech category is monoidal. For descended objects $A_\bullet,B_\bullet$, the degree-$n$ sheaf of the product is
\begin{equation}\label{eq:resolved-product}
 (A_\bullet*_{\mathrm{desc}}B_\bullet)_n
   = \Tot_{[j]\in\Delta}
        \R(\pi_{n,j})_*\bigl(\pi_a^*A_j\otimes\pi_b^*B_j\bigr).
\end{equation}
Here $\pi_a,\pi_b:D_{n,j}\to E_j$ are the input projections and $\pi_{n,j}:D_{n,j}\to E_n$ is the output projection. The unit has degree-$n$ component the constant sheaf on $r_n^{-1}(u(M_Q))$, extended by zero to $E_n$. The comparison of \cref{thm:cech} identifies \eqref{eq:resolved-product} with convolution \eqref{eq:reduced-convolution}.
\end{theorem}
\begin{proof}
At fixed $n$, the space $D_{n,j}$ is the degree-$j$ term of the \v{C}ech nerve of $D_{n,0}\to Z_n$. An entry is a pair of input lifts, and repeating or erasing an entry acts on both inputs at once. Inverse image along any of these maps agrees with the coefficient sheaf in the new degree, by the descent data of $A_\bullet$ and $B_\bullet$. The natural map from a sheaf to the pushforward of its inverse image then gives the cosimplicial maps after pushing to $E_n$.

By \cref{thm:cech} the two input objects correspond to sheaves $A,B$ on $Q$. Let $F$ on $Z_n$ be the inverse image of $p_a^*A\otimes p_b^*B$ under its map to $Q^{(2)}$. The coefficients in \eqref{eq:resolved-product} are pullbacks of $F$ to the nerve. Write $g_n:Z_n\to E_n$ for the projection. Since $\R(g_n)_*$ is a right adjoint, it preserves totalizations. Applying \eqref{eq:cohomological-descent} on $Z_n$ identifies \eqref{eq:resolved-product} with $\R(g_n)_*F$, and the defining Cartesian square of $Z_n$ gives
\[
 \R(g_n)_*F\simeq r_n^*\R(m_Q)_*\bigl(p_a^*A\otimes p_b^*B\bigr).
\]
In particular the totalization, though formed in the unbounded category, is constructible and bounded. For any face or degeneracy map on the output level the diagrams defining $D_{n,j}$ are Cartesian over $E_n$. The proper base-change maps give compatible output restrictions. Under the displayed equivalence these are the restrictions of $r_n^*(A*B)$. Hence the equivalence is one of descent objects. The unit assertion follows by proper base change for the unit embedding. The higher coherences are those of the equivalent enhanced convolution category in \eqref{eq:reduced-convolution}.
\end{proof}

This formula separates two integrations. Over a reduced output arrow, convolution on $Q$ integrates over its reduced factorizations. Descent in \eqref{eq:resolved-product} identifies all presentations of each such factorization. With an identity groupoid each output has one reduced factorization, and the result is the levelwise tensor of \cref{thm:cech}. The kernels on the presentation still differ: \eqref{eq:resolved-product} uses related input and output representatives resolved by the nerve, while the levelwise tensor uses the small diagonal of $E_n$. For general groupoids the convolution is $E_1$. For a pair groupoid the reduced factorizations are themselves positive-dimensional, as the calculation in \cref{sec:pair-example} shows.

\section{Examples}\label{sec:examples}

\subsection{The circle over a point}\label{sec:circle-example}

For $r:S^1\to\pt$, the coisotropic $C$ is the zero section of $T^*S^1$, and $L_2=C\times C$. This is a case of the relational groupoid associated to a Lagrangian in \cite[Section~4.2]{CC}. The degree-zero term of the descent diagram is $\Sh(S^1)$, and $E_j=(S^1)^{j+1}$. The totalization is $\operatorname{Perf}(\kk)$, the category of perfect complexes of $\kk$-vector spaces. In particular the descended unit has endomorphism cohomology $\kk$ in degree zero. The ambient zero section has
\[
 \HF^*_{T^*S^1}(S^1,S^1)\cong H^*(S^1;\kk).
\]
One can see this directly by perturbing the zero section by the graph of a small Morse differential. Its Floer complex computes Morse cohomology. On the sheaf side, $T(\bfk_{S^1})$ has stalk $\kk\oplus\kk[-1]$, and the corresponding stalk of $T^2(\bfk_{S^1})$ is $\kk\oplus\kk[-1]^{\oplus 2}\oplus\kk[-2]$. Thus both ambient self-Floer theory and ordinary kernel convolution detect vertical cohomology.

\subsection{The Hopf fibration}

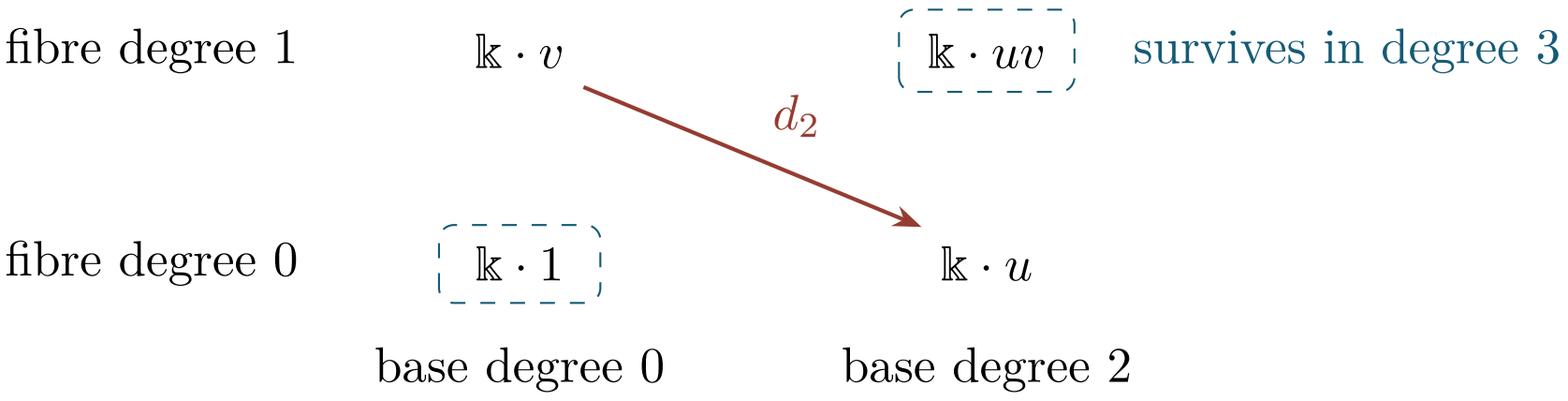
\begin{figure}[btp]
\centering
\begin{tikzpicture}[diagram text,x=1cm,y=1cm]
  \node at (-1.4,1.55) {fibre degree $1$};
  \node at (-1.4,0.05) {fibre degree $0$};
  \node (v) at (1.2,1.55) {$\kk\cdot v$};
  \node (uv) at (4.5,1.55) {$\kk\cdot uv$};
  \node (one) at (1.2,0.05) {$\kk\cdot 1$};
  \node (u) at (4.5,0.05) {$\kk\cdot u$};
  \node at (1.2,-0.70) {base degree $0$};
  \node at (4.5,-0.70) {base degree $2$};
  \draw[diagram arrow,descentred,thick] (v.south east) -- node[midway,above right] {$d_2$} (u.north west);
  \draw[descentblue,dashed,rounded corners=3pt] (0.63,-0.23) rectangle (1.77,0.32);
  \draw[descentblue,dashed,rounded corners=3pt] (3.88,1.26) rectangle (5.12,1.84);
  \node[text=descentblue,anchor=west] at (5.4,1.55) {survives in degree $3$};
\end{tikzpicture}
\caption{The Leray page for the Hopf fibration $S^1\to S^3\to S^2$. The isomorphism $d_2(v)=u$ after normalization removes the classes of total degrees $1$ and $2$. The boxed entries survive and give $H^*(S^3;\kk)$.}
\label{fig:hopf}
\end{figure}

\begin{remark}\label{rem:hopf}
For the Hopf bundle $r:S^3\to S^2$, the case $\ell=1$ of \cref{cor:sharp-hopf}, the Thom triangle of \cref{thm:ambient-morphisms} gives the extension
\begin{equation}\label{eq:hopf}
 \bfk_{S^2}\longrightarrow A_r\longrightarrow
 \bfk_{S^2}[-1]\xrightarrow{\,e_r\,}\bfk_{S^2}[1],
\end{equation}
with $e_r$ the Euler generator up to sign. In the Leray spectral sequence this is the transgression $d_2$ from fibre degree $1$ to base degree $2$ (\cref{fig:hopf}). The ambient zero-section cohomology is $H^*(S^3;\kk)$, and the descended unit has cohomology $H^*(S^2;\kk)$ by \eqref{eq:mapping}.
\end{remark}

\section{Wrapped toric convolution and mirror symmetry}\label{sec:toric-hms}

Let $X_\Sigma$ be a smooth complete complex toric variety, with character lattice $M$, cocharacter lattice $N$, and fan $\Sigma\subset N_{\mathbb R}$. Write $Q=M_{\mathbb R}/M$ and $a:Q\times Q\to Q$ for addition. Identify $T^*Q=Q\times N_{\mathbb R}$. For a cone $\sigma$, let $Q_\sigma$ be the image in $Q$ of the annihilator of its linear span. The FLTZ conic Lagrangian is
\[
 \Lambda_\Sigma=\bigcup_{\sigma\in\Sigma} Q_\sigma\times(-\sigma)
\]
in the sign convention of \cite{Kuwagaki}. The coherent--constructible correspondence originates in Bondal's construction and Treumann's embedding theorem \cite{Treumann}. Fang--Liu--Treumann--Zaslow relate its cotangent realization to toric mirror symmetry \cite{FLTZ,FLTZHMS}. We use complex coefficients throughout this section.

\subsection{Compactness of the convolution kernels}

\begin{lemma}\label{lem:fltz-subgroupoid}
The conic Lagrangian $\Lambda_\Sigma$ is a subgroupoid as a subset of $T^*Q\rightrightarrows N_{\mathbb R}$.
\end{lemma}
\begin{proof}
For the torus the cotangent groupoid is the bundle of groups $Q\times N_{\mathbb R}$, with source and target $\xi$ and multiplication $(x,\xi)(y,\xi)=(x+y,\xi)$. This also follows from the cotangent multiplication equation in \cref{sec:cotangent-groupoids}. Let $\sigma(\xi)$ be the unique cone whose relative interior contains $-\xi$. All other cones containing $-\xi$ have $\sigma(\xi)$ as a face, so their annihilators map into $Q_{\sigma(\xi)}$. The arrows of $\Lambda_\Sigma$ over $\xi$ form precisely the subtorus $Q_{\sigma(\xi)}$. Each of these contains its unit and is closed under multiplication and inversion. The statement concerns the underlying subset, which can be singular where the cone changes.
\end{proof}

\begin{lemma}\label{lem:toric-compact}
Torus convolution $A*B=\R a_*(A\boxtimes B)$ restricts to a symmetric monoidal product on $\mathcal D_{\Lambda_\Sigma}(Q)^{\mathrm c}$ with unit the skyscraper $\delta_0$ at the identity.
\end{lemma}
\begin{proof}
For a smooth complete toric variety, the coherent--constructible correspondence identifies the compact sheaves with microsupport in $\Lambda_\Sigma$ with the bounded constructible sheaves with finite-dimensional stalks and that same microsupport \cite[Theorem~6.2 and Corollary~12.10]{Kuwagaki}. We use this identification of objects to test compactness.

By \cref{lem:fltz-subgroupoid,prop:multiplicative-stop}, the convolution of compact objects stays constructible with microsupport in $\Lambda_\Sigma$, so it is compact. Its unit $\delta_0$ lies in the same category, since $\Lambda_\Sigma$ contains the cotangent fibre over the identity. For the symmetric monoidal coherences, apply the lax symmetric monoidal correspondence functor of the sheaf six operations \cite[Remark~6.17, p.~58]{Volpe} to the abelian group object $Q$ in locally compact Hausdorff spaces, using the graph spans of the addition maps. The resulting $k$-ary operations are $(a_k)_!(A_1\boxtimes\cdots\boxtimes A_k)$, where $a_k:Q^k\to Q$ is addition and is proper. They preserve compactness on these inputs by the binary result and the unit, so the symmetric monoidal structure restricts to the compact subcategory.
\end{proof}

This proof checks the stop on the actual convolution. Properness of $a$ alone does not identify the stopped right adjoint with $a^!$. For example, for the fan of $\mathbb P^1$, the nonzero covectors of the stop lie over $0\in Q=S^1$. The conormal of $a^{-1}(0)$ contains covectors over $(x,-x)$ for $x\ne0$, so $a^!\delta_0$ can leave the product stop.

\begin{theorem}\label{thm:wrapped-toric-product}
Let $r:E\to Q$ be a surjective real analytic submersion of compact manifolds with connected fibres, and assume inversion on $Q$ has a real analytic involutive lift to $E$. Put $\Lambda_{\Sigma,n}=r_n^\sharp\Lambda_\Sigma$ and
\[
 \mathcal P_{\mathrm{desc}}=
 \lim_{[n]\in\Delta_{\mathrm{inj}}}\mathcal D_{\Lambda_{\Sigma,n}}(E_n)^{\mathrm c}.
\]
For $A_\bullet,B_\bullet\in\mathcal P_{\mathrm{desc}}$, the formula \eqref{eq:resolved-product} computes their product in $\mathcal P_{\mathrm{desc}}$. At every fixed output level $n$, each term indexed by $j$ and its totalization belong to $\mathcal D_{\Lambda_{\Sigma,n}}(E_n)^{\mathrm c}$. The comparison of \cref{thm:wrapped-descent} identifies the resulting symmetric monoidal category with $(\mathcal D_{\Lambda_\Sigma}(Q)^{\mathrm c},*)$.
\end{theorem}
\begin{proof}
Use \cref{thm:wrapped-descent} to write the two inputs as $r_j^*A$ and $r_j^*B$, together with their coherences, for compact $A,B$ on $Q$. By initiality the face cones extend in the large sheaf categories to the full cones of pullbacks, with the degeneracy compatibilities on these inputs. Let $A_{r,j}=\R(r_j)_*\bfk_{E_j}\simeq A_r^{\otimes(j+1)}$, which is locally constant and perfect. For torus addition, the space $Z_n$ of \cref{sec:cotangent-groupoids} is $(Q\times Q)\times_{a,Q,r_n}E_n$. The map $D_{n,j}\to Z_n$ is the base change of $r_j\times r_j$ along $Z_n\to Q\times Q$. The direct image of its constant sheaf is the inverse image of $A_{r,j}\boxtimes A_{r,j}$, by proper base change and the exterior-product K\"unneth map. Use the projection formula for $D_{n,j}\to Z_n$ and then proper base change for $Z_n\to E_n$. This gives the natural levelwise identification
\begin{equation}\label{eq:toric-compact-stages}
 \R(\pi_{n,j})_*(\pi_a^*r_j^*A\otimes\pi_b^*r_j^*B)
 \simeq r_n^*\bigl((A\otimes A_{r,j})*(B\otimes A_{r,j})\bigr).
\end{equation}
Tensor by $A_{r,j}$ preserves the stop and compactness by dualizability, as in \cref{lem:nilpotent-gauge-fibre}. By \cref{lem:toric-compact,lem:wrapped-adjoints}, the right side belongs to the claimed compact category.

To compute the totalization in the unbounded sheaf category, observe that $D_{n,\bullet}$ is the nerve of $D_{n,0}\to Z_n$ and the input sheaves come by pullback from $Z_n$, so \eqref{eq:cohomological-descent} applies to them. The right adjoint $\R(g_n)_*$ commutes with this totalization, giving the formula by base change along $r_n$. This object is compact by the same two lemmas. Since the compact inclusion is full, this totalization also represents the limit of the diagram in the compact category. The calculation is natural in $n$, and symmetric monoidal coherences transport from the reduced convolution. The unit lifts $\delta_0$.
\end{proof}

\begin{corollary}\label{cor:toric-hms}
There is a symmetric monoidal equivalence
\begin{equation}\label{eq:toric-hms}
 (\mathcal P_{\mathrm{desc}},*_{\mathrm{desc}})\simeq
 (\operatorname{Perf}(X_\Sigma),\otimes^{\mathbf L}).
\end{equation}
In the Ganatra--Pardon--Shende convention, the left side uses the opposites of the perfect partially wrapped categories. The bounded formula of \cref{thm:groupoid-descent} agrees with this product on descended objects.
\end{corollary}
\begin{proof}
The symmetric monoidal coherent--constructible correspondence for toric varieties \cite[Theorem~3.10]{Sun} identifies the convolution in \cref{lem:toric-compact} with derived tensor on perfect complexes, using the smooth normalization \cite[Proposition~9.5]{Kuwagaki}. By \cref{thm:wrapped-toric-product}, the kernel resolution on the face limit gives this same convolution. To compare the bounded formula, take the bounded constructible representatives of the perfect sheaves on $Q$. Their pullbacks give the same kernel diagram in both models.
\end{proof}

\subsection[The Heisenberg circle bundle]{The Heisenberg presentation of the mirror of \texorpdfstring{$\mathbb P^1\times\mathbb P^1$}{P1 times P1}}\label{sec:hms-heisenberg}

\begin{figure}[tbp]
\centering
\begin{tikzpicture}[diagram text,x=1cm,y=1cm]
  \draw[fill=descentblue!6,draw=descentblue,semithick] (0,0) rectangle (3.4,2.0);
  \node[below left] at (0,0) {$(0,0)$};
  \node[below right] at (3.4,0) {$(1,0)$};
  \node[above left] at (0,2) {$(0,1)$};
  \node[above right] at (3.4,2) {$(1,1)$};
  \draw[diagram arrow,descentred] (0,1.05) -- node[above] {$z\longmapsto z+y$} (3.4,1.05);
  \node at (1.7,0.45) {base square in $(x,y)$};
  \draw[diagram arrow,descentblue] (4.0,0) -- node[right] {fibre coordinate fixed} (4.0,2);
\end{tikzpicture}
\caption{The Heisenberg circle bundle. Passing from the left edge to the right edge changes the circle coordinate by $y$. Passing from the bottom edge to the top edge leaves it fixed.}
\label{fig:hms-heisenberg}
\end{figure}
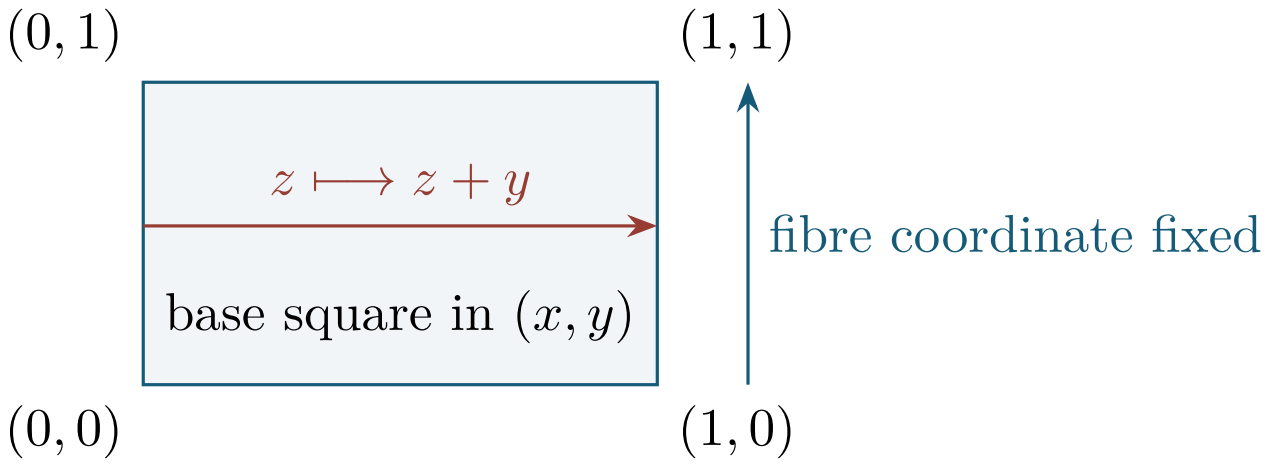

Let $G=\mathbb R^3$ with multiplication
\[
 (x,y,z)(x',y',z')=(x+x',y+y',z+z'+xy'),
\]
and let $\Gamma=\mathbb Z^3\subset G$. Its left translations act freely and properly discontinuously. Each orbit has a representative in $[0,1]^3$, by first translating $x$ and $y$ by integers and then translating $z$. Thus the left quotient $E=\Gamma\backslash G$ is a compact real analytic manifold. Projection to $(x,y)\bmod\mathbb Z^2$ is a principal circle bundle $r:E\to T^2$, with fibre coordinate $z\bmod\mathbb Z$. In these coordinates left multiplication by $(1,0,0)$ changes the fibre coordinate by $y$, as in \cref{fig:hms-heisenberg}. The universal cover of $E$ is $G$ and its fundamental group is $\Gamma$. The commutator of $(1,0,0)$ and $(0,1,0)$ is $(0,0,1)$. A section would trivialize this principal circle bundle and give fundamental group $\mathbb Z^3$, contradicting the commutator calculation. The map $(x,y,z)\mapsto(-x,-y,z)$ is an involutive group automorphism preserving $\Gamma$, so it descends to the required lift of inversion.

The circle-valued transition $y\mapsto y\bmod\mathbb Z$ across the vertical seam has winding number one. The horizontal seam has zero translation. The obstruction to extending a section from the boundary of the base cell across that cell is the degree of this transition, so the Euler class is a generator of $H^2(T^2;\mathbb Z)$ up to orientation sign. In particular the Gysin triangle is non-split for the constant sheaf, which lies in the compact toric category since it is bounded constructible with zero-section microsupport. The class $e:\bfk_Q[-2]\to\bfk_Q$ vanishes under the first graph functor and is detected in the totalization through degree one by \cref{thm:descent-depth}.

The Euler class also determines the genus in this example. The circle bundle trivializes on a punctured torus and a disk covering the missing point, since their second integral cohomology groups vanish. Thus $\operatorname{secat}(r)=2$, and \cref{thm:schwarz} gives $\operatorname{exp}_{\mathbb C}(r)=2$ because the Euler class belongs to $\ker r^*$. For the product fan of $\mathbb P^1\times\mathbb P^1$, apply \cref{cor:toric-hms} to this $r$. The descent unit has level-$j$ sheaf $r_j^*\delta_0$, the constant sheaf on $F^{j+1}$ extended by zero to $E_j$, where $F=r^{-1}(0)\cong S^1$. Closed extension by zero is fully faithful, so at level zero
\[
 \RHom_E(r^*\delta_0,r^*\delta_0)
 \simeq\RG(F;\bfk_F).
\]
Its degree-one cohomology is $\kk$. In the totalization the unit endomorphism complex is computed by
\begin{equation}\label{eq:hms-unit}
 \RHom_{\mathrm{desc}}(\mathbf 1,\mathbf 1)
 \simeq\Tot_{[j]\in\Delta}\RG(F^{j+1};\bfk_{F^{j+1}})
 \simeq\kk .
\end{equation}
The first equivalence follows from \eqref{eq:mapping} and full faithfulness of extension by zero at every level. For the second, the diagram of powers of $F$ is the nerve of $F\to\pt$. Inserting a chosen point of $F$ in the first coordinate gives the contraction of the augmented cochain diagram as in \cref{sec:cohomological-descent}. In particular the first alternating face map sends a generator $v$ of $H^1(F)$ to $p_1^*v-p_0^*v\ne0$. Thus the ambient degree-one class does not descend. This is compatible with the B-side value $\RHom(\cO_{X_\Sigma},\cO_{X_\Sigma})=\R\Gamma(X_\Sigma,\cO_{X_\Sigma})\simeq\mathbb C$.

We now evaluate \eqref{eq:resolved-product} on two non-unit objects. Write $U=(\mathbb R/\mathbb Z)\setminus\{0\}$, $i:U\hookrightarrow S^1$, and $P=i_!\bfk_U[1]$. Under the nonequivariant coherent--constructible correspondence, $\cO_{\mathbb P^1}(1)$ gives $P$. Indeed, the equivariant sheaf is the costandard sheaf on the interior of the unit interval \cite[Theorem~3.7]{FLTZ}. The covering map $\mathbb R\to S^1$ restricts on the open interval to a homeomorphism onto $U$, and the nonequivariant passage is its $!$-pushforward \cite{Treumann}. The unit bundle gives $\delta_0$. The correspondence commutes with exterior products in these examples: the affine theta resolutions on a product are the exterior products of those on the two factors, and their sheaf images and covering pushforwards have the same property \cite[proof of Corollary~3.13]{FLTZ}. Thus the two input line bundles $\cO(1,0)$ and $\cO(0,1)$ give
\[
 B_{10,j}=r_j^*(P\boxtimes\delta_0),\qquad
 B_{01,j}=r_j^*(\delta_0\boxtimes P).
\]

Fix an output level $n$. In $D_{n,j}$ the integrand for this pair is $\bfk[2]$ extended by zero from the locally closed locus of reduced input pairs $((x,0),(0,y))$ with $x,y\in U$. The output condition on $\mathbf h$ is $r_n\mathbf h=(x,y)$. Denote the locus by $W_{n,j}$ and the open output region by $O_n=r_n^{-1}(U\times U)$, with inclusion $i_n:O_n\hookrightarrow E_n$. Forgetting the input lifts gives a proper map $\rho_{n,j}:W_{n,j}\to O_n$, with fibre
\[
 r^{-1}(x,0)^{j+1}\times r^{-1}(0,y)^{j+1}.
\]
The $j$-th output of \eqref{eq:resolved-product} is $(i_n)_!\R(\rho_{n,j})_*\bfk[2]$. To see this, use properness of $\pi_{n,j}$ to compute with $!$-pushforward, which composes with extension by zero along the locally closed inclusion of $W_{n,j}$, and then use properness of $\rho_{n,j}$.

In the Heisenberg bundle, the maps $x\mapsto[x,0,0]$ and $y\mapsto[0,y,0]$ are well defined on the two coordinate circles. The change of $z$ under integer translation in the first coordinate vanishes along $y=0$, and integer translation in the second preserves $z$. These two sections give a section of $W_{n,0}\to O_n$. Inserting its pair as the first input pair contracts the augmented cosimplicial diagram of the $\R(\rho_{n,j})_*\bfk[2]$ to $\bfk_{O_n}[2]$, by the face identities in \cref{sec:cohomological-descent}. A split augmented limit is preserved by any functor, so applying $(i_n)_!$ keeps this contraction. Consequently
\[
 (B_{10}*_{\mathrm{desc}}B_{01})_n
   \simeq (i_n)_!\bfk_{O_n}[2]
   \simeq r_n^*(P\boxtimes P).
\]
The section insertion uses only the reduced input pair, so the contractions commute with the output restrictions. The result is the descent object for the costandard sheaf of the open unit square, whose line bundle is $\cO(1,1)$ by the polytope calculation. If one uses only $j=0$ in \eqref{eq:resolved-product}, the stalk over $O_n$ instead contains the factor $H^*(S^1\times S^1;\kk)$. The full diagram removes it.

One can compute the morphisms from the convolution unit directly. The costalk of $P$ at $0$ is $\kk^{\oplus2}[0]$: a sufficiently small interval about $0$ meets $U$ in two open intervals, each with compactly supported cohomology $\kk[-1]$, and $P$ includes the shift $[1]$. The costalk of $P\boxtimes P$ at $(0,0)$ is its tensor square. By \cref{thm:wrapped-descent} this gives
\[
 \RHom_{\mathrm{desc}}(\mathbf 1,B_{10}*_{\mathrm{desc}}B_{01})
     \simeq \kk^{\oplus4}[0].
\]
This is the section space of $\cO(1,1)$ under the mirror equivalence.

\section{Toward singular and field-theoretic presentations}\label{sec:open}

The path-space construction of Cattaneo--Contreras provides a relational integration of a Poisson manifold even when the space of cotangent-homotopy classes is singular \cite{CC}. For integrable targets the reduction is the usual source-simply-connected groupoid under the hypotheses of the classical reduction theorem \cite{CF,CrF}. For other targets the local-section identification in \cref{rem:transverse} does not supply the transverse Fredholm data used by the polygon model. In particular there need not be a finite-dimensional manifold $H$ with a tangent bundle along which to pose \eqref{eq:transverse-cr}. For zero Poisson tensor the reduction and the transverse equation can be written explicitly, as in \cref{sec:psm-zero}.

\begin{problem}
Construct transverse Floer categories on a system of finite-dimensional local presentations of the cotangent-homotopy groupoid, with comparison functors on its nerve. Require compatibility with $L_3$ and $L_1$, independence under refinements of the presentations, and recovery of \cref{rem:transverse,thm:cech} on the corresponding smooth models.
\end{problem}

A proposed extension has to specify whether its gauge arrows are the thin equivalence relation or a groupoid presenting a quotient stack. In the second case isotropy and higher identifications may act on branes and on their orientation lines. The proposed higher Fukaya categories of shifted symplectic stacks in \cite{PS} give another framework in which such quotient data can be considered. The set of exterior endpoints of a canonical relation cannot encode this action. A comparison to ambient quilted Floer counts would also need transversality and compactness for the chosen local models, including a treatment of shrinking strips. The cohomology and extension class in \cref{rem:hopf} are tests for any comparison that replaces the fibre terms by local constants.

Relational convolution with compatible Haar systems already has a classical reduction theorem \cite{CMWconv}. A separate approach to the Poisson sigma model uses BV--BFV quantization and recovers the Moyal product for constant Poisson structures \cite{CMWpsm}. The present construction gives graph-kernel functors and a sheaf-valued descent model. A relationship to field-theoretic pushforwards would require comparison maps between the corresponding states, coherences and gluing operations. Outside proper cotangent presentations, extending the wrapped comparison would require compactness preservation for the proposed face functors. \Cref{prop:degeneracy} gives an obstruction to requiring the same of all degeneracies.

\section{Discussion}

The fibrewise-join calculation identifies each finite stage of the reconstruction of wrapped morphisms. The module sectional category comparison shows which part of the exponent is already captured by rational cochain modules and where monodromy must be retained in the sheaf category. The strict examples distinguish this stage of the reconstruction from both the cup-length test and the existence of sections. The Heisenberg computation tests the same presentation at the level of the toric tensor product. A comparison with geometric quilt functors would have to account for the ambient morphism bimodule and these finite-stage obstructions.

\appendix
\section{Transverse Floer comparisons}\label{sec:transverse-appendix}

For a smooth reduction with chosen Floer data, the local-lift description compares the transverse polygon equation with the reduced one. The pair-groupoid example computes the difference between transverse and ambient morphisms. The zero-Poisson example gives the quotient equation in path-space coordinates.

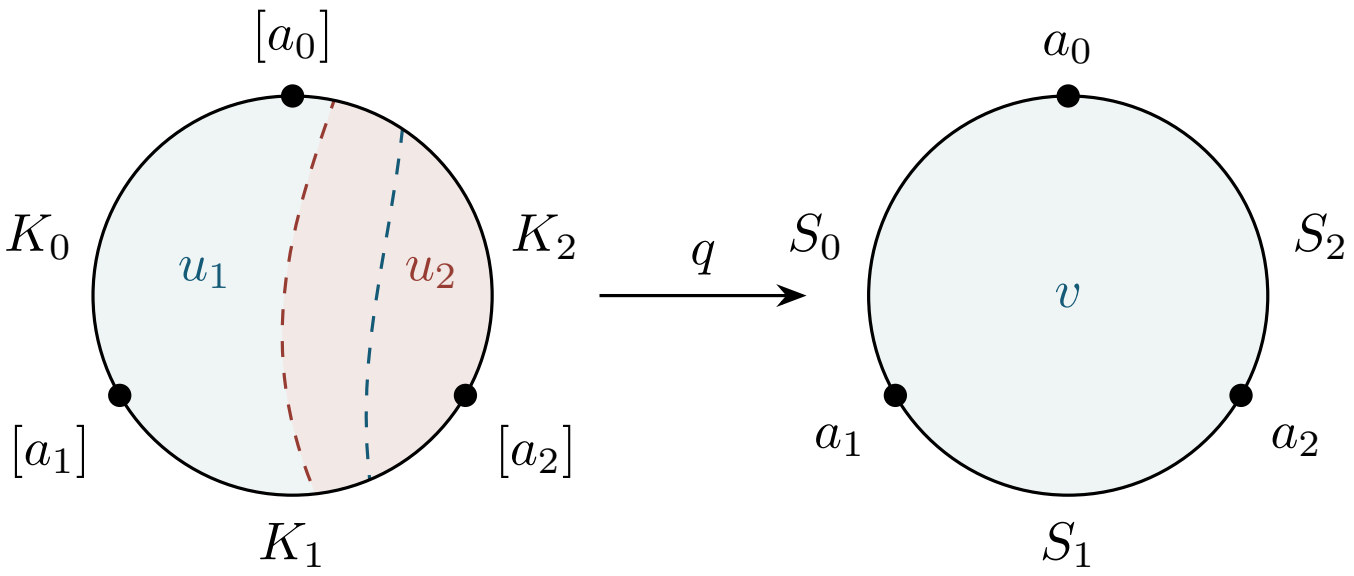
\begin{figure}[tbp]
\centering
\begin{tikzpicture}[diagram text]
  \begin{scope}[shift={(0,0)}]
    \fill[descentblue!7] (0,0) circle (1.32);
    \begin{scope}
      \clip (0,0) circle (1.32);
      \fill[descentred!12] (0.20,-1.42) to[out=115,in=250] (0.35,1.50) -- (1.6,1.50) -- (1.6,-1.42) -- cycle;
      \draw[descentred,semithick,dashed] (0.20,-1.42) to[out=115,in=250] (0.35,1.50);
      \draw[descentblue,semithick,dashed] (0.55,-1.50) to[out=100,in=267] (0.76,1.50);
    \end{scope}
    \draw[semithick] (0,0) circle (1.32);
    \node[text=descentblue] at (-0.58,0.15) {$u_1$};
    \node[text=descentred] at (0.92,0.15) {$u_2$};
    \node[diagram point,label={above:$[a_0]$}] at (90:1.32) {};
    \node[diagram point,label={below left:$[a_1]$}] at (210:1.32) {};
    \node[diagram point,label={below right:$[a_2]$}] at (330:1.32) {};
    \node at (-1.68,0.39) {$K_0$};
    \node at (1.67,0.39) {$K_2$};
    \node at (0,-1.65) {$K_1$};
  \end{scope}
  \draw[diagram arrow] (2.03,0) -- node[above] {$q$} (3.40,0);
  \begin{scope}[shift={(5.13,0)}]
    \draw[semithick,fill=descentblue!7] (0,0) circle (1.32);
    \node[text=descentblue] at (0,0) {$v$};
    \node[diagram point,label={above:$a_0$}] at (90:1.32) {};
    \node[diagram point,label={below left:$a_1$}] at (210:1.32) {};
    \node[diagram point,label={below right:$a_2$}] at (330:1.32) {};
    \node at (-1.67,0.39) {$S_0$};
    \node at (1.67,0.39) {$S_2$};
    \node at (0,-1.65) {$S_1$};
  \end{scope}
\end{tikzpicture}
\caption{A triangle with two local lifts and its projected map. The strip between the dashed curves belongs to both lift domains. On that strip $q u_1=q u_2$. The points mark the two inputs and the output. Boundary arcs are labelled by the lifted branes $K_i$ and reduced branes $S_i$.}
\label{fig:polygon}
\end{figure}

\begin{remark}[The transverse polygon model]\label{rem:transverse}
Let $q:C\to H$ be a smooth coisotropic presentation with a chosen uncurved Fukaya theory $\cF(H)$. Denote the transverse category by $\cF_{\cR}(X,C)$. An object is a saturated lift $K=q^{-1}(S)$ of an admissible brane $S$, with brane data on $TK/\ker\dd q\simeq q^*TS$ and the local system pulled back with its descent isomorphism. An equivalent specification of the coefficients is a local system on $K$ with a cocycle over $K\times_S K$. Local sections of $q|_K$ descend it to $S$.

A chord or polygon is represented by local maps $u_a$ to $C$, with boundary on the corresponding lifts and with $(u_a,u_b)\in L_2$ on overlaps. We identify collections of lifts that agree modulo $L_2$ on a common refinement (\cref{fig:polygon}). At an end the condition is convergence to the transverse chord with its time parameter. With $N_C=TC/\ker\dd q\simeq q^*TH$, the local equation is
\begin{equation}\label{eq:transverse-cr}
 \bigl([\dd u_a]-Y_{N_C}(u_a)\bigr)^{0,1}_{J_{N_C}}=0,
\end{equation}
where $J_{N_C}$ and $Y_{N_C}$ are induced by the reduced Floer data. The morphism complex is generated by the chord classes, with each summand the transverse orientation line tensored with the homomorphisms of the endpoint coefficient fibres and the chosen Floer coefficients. Use the completion of the reduced theory if it requires one. The operation $\mu^k$ counts rigid classes of $(k+1)$-gons with the reduced weight and orientation and boundary parallel transport.

The maps $qu_a$ glue to a solution in $H$. Conversely, compose a reduced solution with local sections of $q$ on the inverse images of their domains. The lifts satisfy the boundary and overlap conditions by saturation and are unique modulo $L_2$. The same argument on the total space of a family identifies families and broken configurations. Transverse variations of a lift glue to sections of $v^*TH$ for $v=qu_a$, with boundary values in $TS$ and the reduced end conditions. The linearization of \eqref{eq:transverse-cr} is therefore the reduced Fredholm operator, with the same determinant and gluing maps. The weights agree by $q^*\omega_H=\omega_X|_C$ and the coefficient descent data. Using reduced convergence, orientation and regularization gives exactly the reduced $A_\infty$ operations \cite{Seidel}. The comparison is compatible with any refinement inducing the same reduced data. If a coherent monoidal package is chosen downstairs, its local lifts have seam condition $L_3$ and unit condition $L_1$ by \eqref{eq:relations}. This construction uses the transverse Fredholm problem throughout.
\end{remark}

\subsection{A pair groupoid with nonzero base Poisson structure}\label{sec:pair-example}

Take $Q=S^1\times S^1$ with the pair groupoid structure, writing $(x,y)$ for the arrow from $y$ to $x$. Its cotangent groupoid is isomorphic to the symplectic pair groupoid of $Y=T^*S^1$ by changing sign on the second covector. In the order $(x,y)$ the symplectic manifold is $H=Y\times\ov Y$; an arrow acts from its second entry to its first. Its base Poisson tensor is the nonzero symplectic Poisson tensor of $Y$ (with the source or target convention). For a connected compact real analytic manifold $F$, let $E=Q\times F$ and let $r$ be the projection. The involution $(x,y,f)\mapsto(y,x,f)$ lifts inversion. The coisotropic prescription gives $X=H\times T^*F$ and $C=H\times F$, up to the same cotangent sign change. The gauge relation is the diagonal in $\ov H\times H$ times the unrestricted relation on two zero sections of $T^*F$.

The multiplication is $(x,y)(y,z)=(x,z)$. For constructible sheaves $A,B,D,G$ on $S^1$, the convolution of two exterior products is
\begin{equation}\label{eq:pair-product}
 (A\boxtimes B)*(D\boxtimes G)
  \simeq (A\boxtimes G)\otimes\RG(S^1;B\otimes D).
\end{equation}
Indeed the sheaf on triples $(x,y,z)$ is the product with middle coefficient $B\otimes D$. Pushforward to $(x,z)$ gives the claimed derived global sections. The unit is supported on the diagonal in $Q$. With $F=S^1$ the term $j=0$ of \eqref{eq:resolved-product} over each output lift has two further cochain factors $\RG(F;\kk)^{\otimes2}$, since both input representatives are unconstrained in their $F$ coordinates. Totalization removes the two auxiliary factors. The middle cohomology in \eqref{eq:pair-product} remains because $y$ varies among genuinely distinct reduced factorizations.

Take $F=S^1$ and let $Z$ be the zero section in $Y$. The brane $S=Z\times Z\subset H$ and its lift $K=S\times F\subset X$ are compact and exact. Both are zero sections after identifying their ambient spaces with cotangent bundles, using covector negation for the factor $\ov Y$. The zero-section calculation of \cref{sec:circle-example} gives their ambient Floer cohomologies as the ordinary cohomologies of the corresponding tori. The transverse and ambient answers for $K$ are
\[
   H^*\Hom_{\cF_{\cR}(X,C)}(K,K)\cong H^*((S^1)^2;\kk),
   \qquad
   \HF_X^*(K,K)\cong H^*((S^1)^3;\kk).
\]
This calculation uses the compact exact Floer category and no representability assumption on a monoidal product. In particular, the full ambient Fukaya subcategory on saturated branes cannot in general recover the transverse theory by keeping the same morphisms.

\subsection{The zero-Poisson path-space presentation}\label{sec:psm-zero}

Take the target of the Poisson sigma model to be a compact manifold $Q$ with zero Poisson tensor. In the boundary presentation of \cite{CF,CC}, a cotangent path $(x,\eta)$ satisfies the constraint that $x(t)$ is constant. Thus a point of the coisotropic locus is a pair $(x,\eta)$ with $x\in Q$ and $\eta(t)\in T_x^*Q$. We describe the reduction using continuous covector paths over $C^1$ base paths, with the weak cotangent pairing. The quotient map and a section are
\[
    q_0(x,\eta)=\left(x,\int_0^1\eta(t)\,\dd t\right),
    \qquad
    (x,\xi)\longmapsto (x,\eta(t)=\xi).
\]
For fixed $x$, two paths with the same integral are related by the linear cotangent homotopy. In the abelian isotropy Lie algebra $T_x^*Q$ the homotopy equation is $\partial_s \eta_s=\partial_t\beta_s$ with $\beta_s(0)=\beta_s(1)=0$. Along the linear interpolation, take $\beta_s(t)=\int_0^t(\eta_1-\eta_0)(u)\,\dd u$. Conversely the homotopy equation preserves the integral. This identifies the gauge classes with $T^*Q$. Concatenation adds the integrated covectors and the constant zero covector path gives the unit.

The weak tautological one-form on the path space restricts on the coisotropic locus to $q_0^*\theta_Q$. Indeed its value on a tangent vector is $\int_0^1\eta(t)(\delta x)\,\dd t$ with $\delta x$ independent of $t$. Consequently the transverse bundle, the projected equation and the local lifts in \cref{rem:transverse} are explicit. With the constant-path section every reduced family has a global lift on each domain. The transverse operator in \cref{rem:transverse} is the operator on $T^*Q$ and gives its Floer counts. This calculation applies directly to the quotient equation in this weak path-space example. An ambient path-space Fredholm theorem would require an analysis of the full Cauchy--Riemann operator.

\section*{Use of generative AI}
Generative AI assisted with literature search, formulation and drafting of the mathematical arguments, and LaTeX preparation of this research draft.

\end{document}